\documentclass[10pt]{article}
\usepackage[T1]{fontenc}
\usepackage{lmodern}
\usepackage[margin=1in]{geometry}
\usepackage{amsmath,amssymb,amsthm,mathtools}
\usepackage{enumitem}
\usepackage[colorlinks=true,linkcolor=blue,citecolor=blue,urlcolor=blue]{hyperref}
\hypersetup{pdftitle={Phase Transitions in Maximum Weighted Spectral Spread}}
\usepackage{microtype}
\usepackage{graphicx,booktabs}
\usepackage{pgfplots}
\usepgfplotslibrary{groupplots}
\pgfplotsset{compat=1.18}
\newcommand{\fitcertificate}[1]{\begingroup\sbox0{#1}%
\ifdim\wd0>\linewidth\resizebox{\linewidth}{!}{\usebox0}%
\else\usebox0\fi\endgroup}
\numberwithin{equation}{section}
\newtheorem{theorem}{Theorem}[section]
\newtheorem{proposition}[theorem]{Proposition}
\newtheorem{lemma}[theorem]{Lemma}
\newtheorem{corollary}[theorem]{Corollary}
\theoremstyle{definition}

\theoremstyle{remark}

\newcommand{\R}{\mathbb R}
\newcommand{\E}{\mathbb E}

\newcommand{\diag}{\operatorname{diag}}

\newcommand{\ip}[2]{\langle #1,#2\rangle}
\newcommand{\norm}[1]{\lVert #1\rVert}

\newcommand{\one}{\mathbf1}

\DeclareMathOperator{\Res}{Res}
\DeclareMathOperator{\Disc}{Disc}

\title{Phase Transitions in Maximum Weighted Spectral Spread}
\author{Wenxin Hou
\thanks{University of South Carolina, Columbia, SC.
({\tt whou@email.sc.edu})}
\and Linyuan Lu
\thanks{University of South Carolina, Columbia, SC.
({\tt lu@math.sc.edu}). The author is partially supported by NSF grants
DMS 2038080 and DMS 2601952.}}
\begin{document}
\maketitle
\begin{abstract}
For fixed positive weights $a,b$, we determine the asymptotic maximum of
$a\lambda_1(G)-b\lambda_n(G)$ over graphs of order $n$.
Writing $s=a/(a+b)$, the normalized maximum has four regimes, with
attaining graphons of balanced bipartite, balanced join, looped-path,
and split type. The middle transition, at
$s_0=0.4419678177\ldots$, has coexistence and a strict derivative jump.
Our second main result determines the entire joint feasible region
of the largest eigenvalue $\mu$ and the negative of the least eigenvalue
$\tau$ of a $[0,1]$-valued graphon. Its upper boundary consists of a
diagonal segment and three algebraic arcs.
The region is not convex,
and every feasible pair has a representative with at most three parts.
A single reduction for smooth increasing spectral objectives establishes
the domain; the weighted-spread formula then follows by taking supporting
lines of its boundary. As a finite-graph consequence,
$\lambda_1(G)-3\lambda_n(G)\le2n$, with equality precisely for balanced
complete bipartite graphs.
\end{abstract}
\setcounter{tocdepth}{1}

\section{Introduction}\label{sec:intro}
Gregory, Hershkowitz, and Kirkland~\cite{GHK} initiated the modern
extremal study of the ordinary adjacency spread and conjectured that the maximum
spread is achieved by the split graph $K_k\vee E_{n-k}$ with
$k=\lfloor2n/3\rfloor$. Here $E_m$ is the edgeless graph on $m$
vertices, and $\vee$ denotes the graph join: all edges between the
two vertex sets are added.
Breen, Riasanovsky, Tait, and Urschel~\cite{BRTU}
proved the conjecture for sufficiently large graphs and determined
the corresponding graphon extremizer. Computational investigations,
theses, and broader accounts of spectral extremal problems include
\cite{Aouchiche2008,Riasanovsky2021,Stanic2015,Stevanovic2014,Urschel2021}.
Extremal spread and related least-eigenvalue problems have also been
studied for cacti~\cite{AP2015}, unicyclic graphs~\cite{FWG2008,Wu-Shu2010},
and bicyclic graphs~\cite{PBA2009}; for unicyclic graphs with prescribed
matching number~\cite{LZZ2007} and bicyclic graphs with prescribed
girth~\cite{WZS2013}; and for bipartite~\cite{BRTU},
outerplanar~\cite{GBT2022,LLLW2022}, planar~\cite{LLLW2022},
$K_{2,t}$-minor-free~\cite{LLW2023}, and
$K_{s,t}$-minor-free graphs~\cite{LLW2025,LLW2026+}.
General bounds on adjacency spread are given in~\cite{Liu-Liu2009}.
Spread problems for other graph matrices have also been studied;
see, for example, the work on Laplacian spread in~\cite{You-Liu2012}.

Brooks, Linz, and Lu~\cite{BLL} studied the generalized spectral gaps
$\lambda_{i+1}(G)-\lambda_{n-j}(G)$ for fixed nonnegative integers
$i,j$. They obtained general upper bounds and proved sharpness for
infinitely many index pairs. In particular, they established the sharp
bound $\lambda_2(G)-\lambda_n(G)\le n/\sqrt2$ and classified its equality
cases for graphs with possible self-loops. Their work extends the spread
problem by varying the eigenvalue indices. The weighted spread considered
here keeps the two extreme indices fixed and varies their relative
coefficients.

Paulin~\cite{Paulin2026} recently proved sharp quadratic inequalities
for the largest adjacency eigenvalues and determined the joint asymptotic
feasible region of $(\lambda_1(G)/n,\lambda_2(G)/n)$. This convex
region is bounded by horizontal and diagonal line segments and an
elliptic arc. In particular,
his description determines the asymptotic maximum of every positive
linear combination $a\lambda_1(G)+b\lambda_2(G)$. This is a related
weighted optimization problem involving the two largest eigenvalues.

Motivated by these results, we consider the weighted spread problem.
Let $G$ be a simple undirected graph of order $n$, with adjacency
eigenvalues $\lambda_1(G)\ge\cdots\ge\lambda_n(G)$.
For $a,b>0$, define its \emph{weighted spectral spread} by
\[
 \operatorname{spr}_{a,b}(G)=a\lambda_1(G)-b\lambda_n(G),\qquad
 F_n(a,b)=\max_{|V(G)|=n}\operatorname{spr}_{a,b}(G).
\]
The normalization
\begin{equation}\label{eq:weights-normalized}
 a\lambda_1-b\lambda_n
 =(a+b)\{s\lambda_1-(1-s)\lambda_n\},\qquad
 s=\frac{a}{a+b},\quad 1-s=\frac{b}{a+b},
\end{equation}
gives $0<s<1$ for positive weights. We extend the normalized problem
to $s=0,1$ by allowing one of the two weights to be zero. 

The endpoint cases are elementary. At $s=0$, the balanced complete
bipartite graph $K_{\lfloor n/2\rfloor,\lceil n/2\rceil}$ minimizes
$\lambda_n(G)$; at $s=1$, the complete graph maximizes
$\lambda_1(G)$. At $s=1/2$, the objective is one half of the
ordinary spectral spread.

We describe how an asymptotically attaining construction changes as
$s$ increases from $0$ to $1$. Between the balanced complete bipartite
and split constructions, two distinct three-part regimes appear.
Our conclusions determine the graphon maximum and the leading term
of $F_n(a,b)$; they do not classify the exact finite-order maximizer
for every $n$.

Graphons and spectral convergence are developed in
\cite{LS,BCLSV,Lovasz}. The adjacency criterion, ellipse equation, and finite-type
viewpoint also appear in the recent spectral-sum work of Kumar,
Liu, Monterde, Pragada, and Tait~\cite{KLMPT}.

A \emph{graphon} is a symmetric measurable function
$W:[0,1]^2\to[0,1]$. Its integral operator is
\[
 (T_Wf)(x)=\int_0^1 W(x,y)f(y)\,dy.
\]
Write $\mu(W)=\sup\sigma(T_W)\ge0$ and
$\nu(W)=\inf\sigma(T_W)\le0$, including zero in the spectrum, and put
$\tau(W)=-\nu(W)$. The normalized extremal problem is
\begin{equation}\label{eq:ratio-normalization}
 m(s)=\max_W\{s\mu(W)+(1-s)\tau(W)\},\qquad0\le s\le1.
\end{equation}
For finite graphs, write
\[
 M_n(s)=\max_{|V(G)|=n}\{s\lambda_1(G)-(1-s)\lambda_n(G)\}.
\]
The normalization by the order is essential: $M_n(s)/n\to m(s)$.
Section~\ref{sec:prelim} supplies the graph-limit justification.

A \emph{$q$-step graphon} is constant on all blocks of a measurable
partition into at most $q$ parts; its block values may lie anywhere in
$[0,1]$. The boundary constructions have block values zero and one; scalar
multiples of them realize every feasible pair. For a symmetric binary matrix $A$ of order $q$ and
$w=(w_1,\ldots,w_q)$ in the simplex
$\Delta_q=\{w_i\ge0:\sum_iw_i=1\}$, let $W_{A,w}$ be the graphon
on a partition with part measures $w_i$ and constant value $A_{ij}$
on the corresponding block. A diagonal entry $A_{ii}=1$ means a
clique part, and $A_{ii}=0$ means an independent part; it does not
introduce loops into the finite simple graphs approximating $W$.
Two parts are \emph{completely joined} when their intervening block
has value one. The four patterns used below are
\begin{equation}\label{eq:all-phase-patterns}
 B=\begin{pmatrix}0&1\\1&0\end{pmatrix},\quad
 H=\begin{pmatrix}1&1&1\\1&0&1\\1&1&0\end{pmatrix},\quad
 P=\begin{pmatrix}1&1&0\\1&0&1\\0&1&0\end{pmatrix},\quad
 S=\begin{pmatrix}1&1\\1&0\end{pmatrix}.
\end{equation}
Thus $H$ is a clique joined to a complete bipartite graphon, $P$ is
a path on three types with a clique at one endpoint, and $S$ is a
split graphon. The word ``looped'' in \emph{looped path} refers only
to the diagonal entry in this finite pattern.

\begin{figure}[!ht]
\centering
\setlength{\unitlength}{1pt}
\begin{picture}(460,103)
\linethickness{0.8pt}
\put(36,55){\line(1,0){48}}
\put(30,55){\circle{12}}
\put(90,55){\circle{12}}
\put(60,15){\makebox(0,0){\large $B$}}
\put(148.6,49.8){\line(3,4){22.8}}
\put(201.4,49.8){\line(-3,4){22.8}}
\put(151,45){\line(1,0){48}}
\put(175,85){\circle*{12}}
\put(145,45){\circle{12}}
\put(205,45){\circle{12}}
\put(175,15){\makebox(0,0){\large $H$}}
\put(266,55){\line(1,0){28}}
\put(306,55){\line(1,0){28}}
\put(260,55){\circle*{12}}
\put(300,55){\circle{12}}
\put(340,55){\circle{12}}
\put(300,15){\makebox(0,0){\large $P$}}
\put(396,55){\line(1,0){48}}
\put(390,55){\circle*{12}}
\put(450,55){\circle{12}}
\put(420,15){\makebox(0,0){\large $S$}}
\end{picture}
\caption{The four extremal types. Filled vertices represent clique
parts (looped types), open vertices represent independent parts
(unlooped types), and edges represent complete joins. Vertex sizes
are schematic; the part measures are specified separately.}
\label{fig:four-phase-types}
\end{figure}
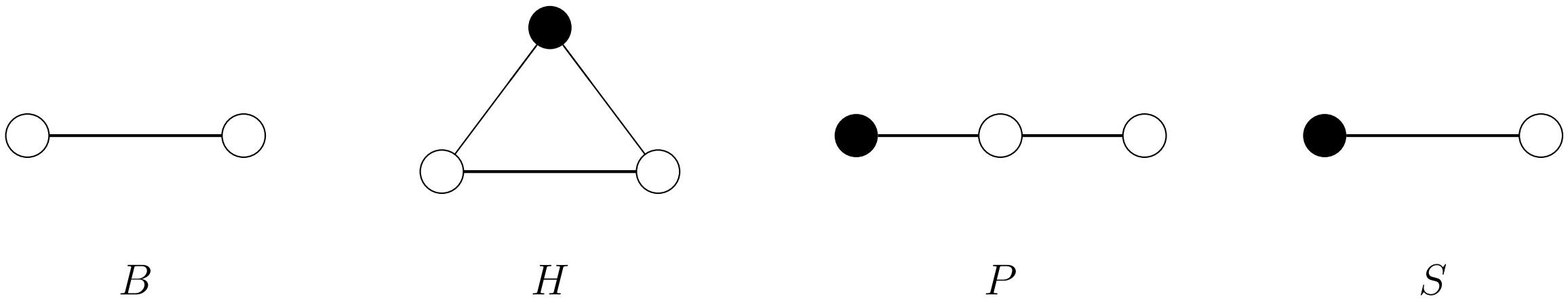

Figure~\ref{fig:four-phase-types} shows the four patterns, with filled
vertices for clique parts and open vertices for independent parts.

We write $A[I]$ for a principal submatrix on the index set $I$;
for example, $A[1234]$ abbreviates $A[\{1,2,3,4\}]$. We write
$J_q$ for the all-ones matrix of order $q$, $0_q$ for the zero matrix,
and $\boldsymbol1$ for an all-ones column of the required size.
The nonzero operator eigenvalues of $W_{A,w}$ are those of its
\emph{symmetric quotient matrix}
\[
 Q_A(w)=D_w^{1/2}AD_w^{1/2},\qquad D_w=\diag(w_1,\ldots,w_q).
\]
Zero eigenvalues are added when necessary. Define
\begin{align}
 S(s)&=\frac{2s-1+2\sqrt{s^2-s+1}}3,\label{eq:split-opt-value}\\
 G(s)&=\begin{cases}
 1/2,&0\le s\le1/4,\\
 \bigl(1+2s+2\sqrt{8s^2-6s+2}\bigr)/7,&1/4<s\le1,
 \end{cases}\label{eq:balanced-H-value}\\
 P_*(s)&=\max_{w\in\Delta_3}
 \{s\lambda_{\max}(Q_P(w))-(1-s)\lambda_{\min}(Q_P(w))\}.
 \label{eq:path-value-definition}
\end{align}
Here $S(s)$ is a scalar function, whereas $S$ in
\eqref{eq:all-phase-patterns} is the split pattern. The function $G$
is the optimized balanced-$H$ value. Section~\ref{sec:comparison}
gives a unique inverse formula for $P_*$
in the regime where it attains the maximum.

\begin{samepage}
\begin{theorem}[Four regimes and three transitions]\label{thm:main}
There is a unique $s_0\in(1/4,1/2)$ for which $G(s_0)=P_*(s_0)$.
It lies in $(1/3,5/11)$. For every $0\le s\le1$,
\begin{equation}\label{eq:main-phase-value}
 m(s)=\begin{cases}
 1/2,&0\le s\le1/4,\\
 G(s),&1/4<s<s_0,\\
 G(s_0)=P_*(s_0),&s=s_0,\\
 P_*(s),&s_0<s<1/2,\\
 S(s),&1/2\le s\le1.
 \end{cases}
\end{equation}
An attaining graphon in each open regime is described in
Table~\ref{tab:phase-diagram}. At $s_0$, both indicated three-part
families attain the maximum, with different spectral radii, and $m$
has a strict derivative jump. In the path regime the maximizing path
mass vector is unique. Some maximizing graphon has at most
three parts for every $0\le s\le1$, and no smaller uniform part bound suffices.
For fixed $a,b>0$,
\[
 F_n(a,b)=(a+b)n\,m\!\left(\frac{a}{a+b}\right)+o(n)\qquad(n\to\infty).
\]
\end{theorem}
\end{samepage}

Our second main result concerns the full feasible set
\[
 \Gamma=\{(\mu(W),\tau(W)):W\text{ is a graphon}\}.
\]
For $k>1$ and $0\le u<1/k$, define
\begin{equation}\label{eq:domain-N}
 N(k,u)=\frac{k-1}{1-u}+\frac{(k-u)(1-ku)}{k-1}
                 +\frac{k(k-1)u}{(k-u)(1-ku)}.
\end{equation}
Put $k_*=2+\sqrt3$. For $1<k<k_*$ let $u(k)$ be the unique root
of $N_u(k,u)=0$ in $(0,1/k)$, and put $u(k_*)=0$.
There is a unique $k_c\in(5/2,3)$ satisfying
\begin{equation}\label{eq:domain-junction}
 N(k_c,u(k_c))=k_c+\frac2{k_c+1}.
\end{equation}
Define
\begin{equation}\label{eq:domain-n}
 \rho(k)=\begin{cases}
 k+2/(k+1),&1\le k\le k_c,\\
 N(k,u(k)),&k_c\le k\le k_*,\\
 k+1/(k-1),&k\ge k_*.
 \end{cases}
\end{equation}
The definitions agree at the junctions.

\begin{samepage}
\begin{theorem}[Complete feasible region]\label{thm:domain}
The entire feasible region is
\begin{equation}\label{eq:domain}
 \boxed{\displaystyle
 \Gamma=\{(m,0):0\le m\le1\}\ \cup\
 \left\{(kt,t):k\ge1,\ 0<t\le\frac1{\rho(k)}\right\}.}
\end{equation}
Every point is realized by a scalar multiple of a binary graphon with
at most three parts. Three is the smallest uniform part bound, even
when arbitrary block values in $[0,1]$ are allowed. The region is
compact and semialgebraic, and it is not convex.
Its upper boundary follows the balanced $H$ family up to $k_c$, the
radially optimized $P$ family from $k_c$ to $k_*$, and the split
family thereafter, together with $\mu=\tau$ for $0\le\mu\le1/2$.
\end{theorem}
\end{samepage}

The two curved junctions are
\[
 (\mu_c,\tau_c)=(0.8194971677295063\ldots,0.3208014404689652\ldots),
 \quad k_c=2.554530822964885\ldots,
\]
\[
 (\mu_*,\tau_*)=
 \left(\frac{1+\sqrt3}{3},\frac{\sqrt3-1}{3}\right).
\]
The spectral ratio $k_c$ differs from the objective weight $s_0$:
the domain includes boundary arcs not selected by any positive linear
objective. This distinction explains why the weighted-spread support
function alone does not determine the full region.

\begin{figure}[!htbp]
\centering
\includegraphics[width=\textwidth]{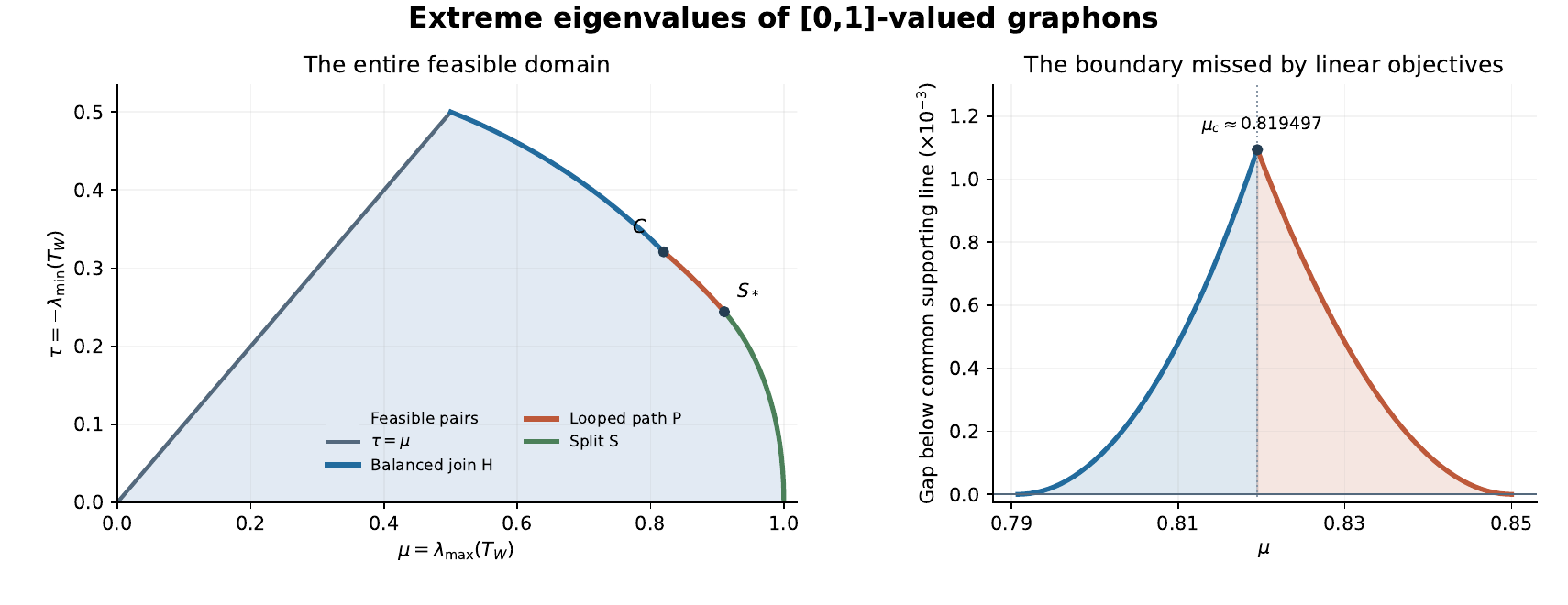}
\caption{The full feasible domain and its gap below the common
supporting line at weighted-spread coexistence. The chord belongs to
the convex hull; its interior is infeasible. Decimal plot samples
illustrate the exact boundary formulas.}
\label{fig:domain}
\end{figure}

Figure~\ref{fig:domain} shows the complete region and the gap below
its common supporting line at coexistence.

\begin{table}[ht]
\centering\small
\renewcommand{\arraystretch}{1.25}
\begin{tabular}{lll}
\toprule
Parameter $s$&An attaining construction&Part measures\\\midrule
$0<s<1/4$&Balanced complete bipartite&$(1/2,1/2)$\\
$1/4<s<s_0$&Balanced $H$&$(c_H,(1-c_H)/2,(1-c_H)/2)$\\
$s_0<s<1/2$&Interior looped path $P$&$(X,Y,Z)/N$\\
$1/2<s<1$&Split $S$&$(c_S,1-c_S)$\\\bottomrule
\end{tabular}
\caption{The four regimes. The formulas for $c_H,c_S$ are
\eqref{eq:balanced-H-mass} and \eqref{eq:split-mass}; the path
parameters have the unique inverse description in
Theorem~\ref{thm:path-unique-inverse}. At $1/4$ the $H$ clique disappears;
at $1/2$ the last path part disappears. At $s_0$ two distinct
constructions coexist at the two contacts of the unique common
supporting line of the $H$ and $P$ boundary arcs.}
\label{tab:phase-diagram}
\end{table}

For the balanced-$H$ regime the clique mass is
\begin{equation}\label{eq:balanced-H-mass}
 c_H(s)=\frac57+\frac{4(3s-2)}{7\sqrt{8s^2-6s+2}}.
\end{equation}
For $1/2\le s\le1$ the clique mass in the split construction is
\begin{equation}\label{eq:split-mass}
 c_S(s)=\frac23+\frac{2s-1}{3\sqrt{s^2-s+1}}.
\end{equation}
In the path regime, the attaining path mass vector is unique and is
given by the inverse parametrization in Section~\ref{sec:comparison}. Numerical solution gives
$s_0\approx0.4419678177$. This decimal locates the transition for
illustration; the theorem defines it exactly by the unique family
crossing, without relying on numerical precision.

\begin{figure}[!ht]
\centering
\input{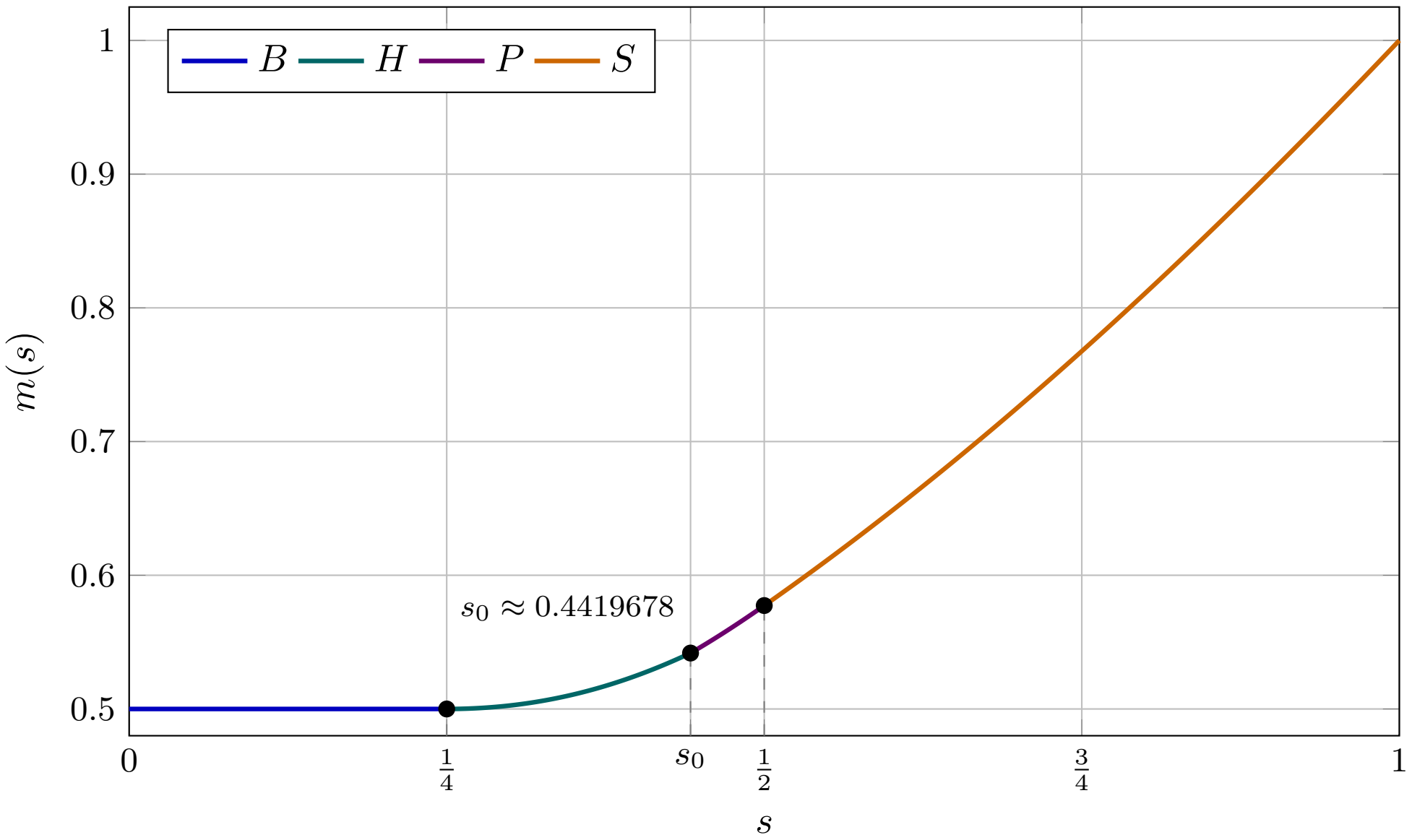}
\caption{The normalized extremal value $m(s)$ on $[0,1]$.
Dots mark $s=1/4$, $s=s_0$, and $s=1/2$.
The corresponding values are $1/2$, approximately $0.5418191$,
and $1/\sqrt3$. The colors indicate the attaining types
$B$, $H$, $P$, and $S$.}
\label{fig:normalized-value}
\end{figure}

The domain also yields the following sharp finite-graph consequence;
its short proof is given in Section~\ref{sec:finite-bipartite}.

\begin{theorem}\label{thm:bipartite}
Let $G$ be a simple graph on $n$ vertices, with adjacency eigenvalues
$\lambda_1(G)\ge\cdots\ge\lambda_n(G)$. Then for any $0\leq s \leq \frac14$, we have
\[
  s\lambda_1(G)- (1-s)\lambda_n(G)\le \frac{n}{2}.
\]
Equality holds if and only if $n$ is even and
$G\cong K_{n/2,n/2}$.
\end{theorem}

The proofs are organized around the feasible region.
Section~\ref{sec:prelim} records graphon compactness and elementary
spectral facts. Sections~\ref{sec:reduction} and~\ref{sec:templates}
give one structural reduction for smooth increasing objectives.
Section~\ref{sec:domain} describes the radial boundary and gives
the main domain proof; Appendix~\ref{app:domain-details} supplies
the supporting calculations, and Appendix~\ref{app:domain-properties}
proves the additional geometric and algebraic assertions. Section~\ref{sec:comparison} derives the four
weighted-spread regimes by supporting-line calculus, and
Section~\ref{sec:finite-bipartite} proves the finite-graph corollary.
The remaining appendices contain the local mass variations, finite
support enumeration, and explicit polynomial sign certificates.

\section{Graphon preliminaries}\label{sec:prelim}
\subsection{Spectra, equivalence, and graph approximation}
We use the real Hilbert space $L^2[0,1]$, with
$\langle f,g\rangle=\int fg$ and $\|f\|_2^2=\int f^2$.
The operator $T_W$ is compact and self-adjoint. Every nonzero spectral
value is an eigenvalue, and the associated eigenfunctions are bounded:
$|\lambda f(x)|\le\|f\|_1\le\|f\|_2$.
The Rayleigh principle identifies $\mu$ as the largest and $\nu$ as
the smallest Rayleigh value, allowing zero as a limiting value.
A nonnegative kernel has a nonnegative top eigenfunction when $\mu>0$.

For an integrable kernel $U$, its \emph{cut norm} is
$\|U\|_\square=\sup_{E,F}|\int_{E\times F}U|$, where $E,F$ are
measurable. The cut distance $\delta_\square$ is the infimum of this
norm after measure-preserving relabelings of the two graphons.
Graphons at cut distance zero are called \emph{weakly isomorphic}.
We work modulo this equivalence. Compactness in cut distance and
continuity of the extreme spectral values for uniformly bounded
kernels imply that the maximum in \eqref{eq:ratio-normalization}
exists; see \cite{BCLSV,Lovasz}. Every graphon is a cut-distance
limit of adjacency graphons of finite simple graphs. Together with
spectral continuity, this lets us pass normalized spectral inequalities
from finite graphs to graphons. Graphons can equivalently be considered
on other standard probability spaces by pulling back to $[0,1]$.

For completeness, represent a graph $G$ by its adjacency graphon
$W_G$, using $n$ equal intervals. Its nonzero eigenvalues are
$\lambda_i(G)/n$. Thus $F_n(a,b)\le(a+b)n\,m(a/(a+b))$.
Conversely, once the three-part reduction is proved, round the part
measures of an attaining binary step graphon to integer multiples of
$1/n$, replace clique parts by cliques, independent parts by independent
sets, and join the prescribed pairs completely. These simple graphs
are called \emph{blow-ups} of the pattern. Their normalized quotient
spectra converge to those of the graphon; removing diagonal vertex
loops changes normalized eigenvalues by at most $1/n$.
This proves the asymptotic assertion in Theorem~\ref{thm:main}.

\begin{lemma}[Elementary bounds and their bipartite equality case]
\label{lem:basic-bounds}
Every graphon satisfies $0\le\tau\le\mu\le1$ and $\tau\le1/2$.
Equality $\tau=1/2$ holds precisely for the balanced complete bipartite
graphon, up to weak isomorphism.
\end{lemma}
\begin{proof}
The operator norm is at most one. If $\tau>0$, choose a unit least
eigenfunction $g=g_+-g_-$. The Rayleigh principle applied to $|g|$
gives $\mu\ge\tau$. If the positive and negative supports have masses
$p,q$ and the two $L^2$ norms are $a,b$, then
\[
 \tau\le2\Bigl(\int g_+\Bigr)\Bigl(\int g_-\Bigr)
 \le2\sqrt{pq}\,ab\le\sqrt{pq}\le\frac{p+q}2\le\frac12.
\]
Equality forces $p=q=1/2$, constant nonzero magnitudes of $g$ on the
two supports, all cross blocks equal to one, and both same-sign
blocks equal to zero. The converse is immediate.
\end{proof}

\section{One reduction for increasing spectral objectives}
\label{sec:reduction}
We work with a $C^2$ function $F:\R^2\to\R$ whose two partial
derivatives are positive. This includes positive linear objectives
and the smooth penalties used to recover arbitrary feasible pairs.
Unless stated otherwise, the structural arguments concern a maximizing
pair satisfying $\mu+2\tau>1$.
For any graphon $U$, let $T_U$ denote its associated integral
operator. For arbitrary unit test functions $f,g$,
\begin{equation}\label{eq:smooth-frame}
 F(\langle f,T_Uf\rangle,-\langle g,T_Ug\rangle)
 \le F(\mu(U),\tau(U)).
\end{equation}
There is no orthogonality constraint on the test functions.

\begin{proposition}\label{thm:spread}
Let $F:\R^2\to\R$ be continuously differentiable with
$F_x>0$ and $F_y>0$ everywhere. Suppose $W$ maximizes
$F(\mu(W),\tau(W))$ and its pair $(\mu,\tau)$ satisfies
\[
 \mu+2\tau>1.
\]
Then a graphon with at most seven parts realizes the same pair.
\end{proposition}
\begin{proof}
\leavevmode\par
\paragraph{The Perron function is positive almost everywhere.}
On a probability subspace of mass $c$, rescaling
Lemma~\ref{lem:basic-bounds} gives the bounds $\mu\le c$ and
$\tau\le c/2$.
Choose a nonnegative unit Perron function $f$, and let $D=\{f>0\}$,
of mass $c$. There are no edges between $D$ and its complement.
Suppose $c<1$. If the restriction to $D$ also has least spectral value
$-\tau$, normalizing $D$ to mass one gives the pair $(\mu/c,\tau/c)$,
contradicting strict increase of $F$. Otherwise $-\tau$ comes from the
complement, so $\mu+2\tau\le c+(1-c)=1$, again a contradiction.
Thus $c=1$ and $f>0$ almost everywhere. The assumption also ensures
$\mu,\tau>0$. Choose a unit eigenfunction $g$ for $-\tau$.

\paragraph{Threshold and ellipse identities.}
Write
\[
 a=F_x(\mu,\tau)>0,\qquad b=F_y(\mu,\tau)>0.
\]
For any unit test functions $h,j$,
\[
 F\bigl(\ip h{T_Uh},-\ip j{T_Uj}\bigr)
 \le F(\mu(U),\tau(U))\le F(\mu,\tau).
\]
At $U=W,h=f,j=g$ equality holds. Keeping $f,g$ fixed and varying
$W$ gives, almost everywhere,
\begin{equation}\label{eq:weighted-local-threshold}
 K(x,y)=af(x)f(y)-bg(x)g(y),\qquad
 W(x,y)=\begin{cases}1,&K(x,y)>0,\\0,&K(x,y)<0.\end{cases}
\end{equation}
No value is prescribed when $K=0$.

Change the underlying probability measure to $(1+\varepsilon h)\,dx$,
where $h$ is bounded with mean zero, and normalize $f,g$ separately.
The derivatives of their selected Rayleigh values are
$\mu\int hf^2$ and $\tau\int hg^2$. Both signs of small
$\varepsilon$ are allowed. Differentiating the displayed global frame
bound therefore gives
\[
 \int h(a\mu f^2+b\tau g^2)=0.
\]
It follows that
\begin{equation}\label{eq:weighted-local-ellipse}
 a\mu f(x)^2+b\tau g(x)^2=a\mu+b\tau\quad\hbox{almost everywhere}.
\end{equation}
This argument does not require simplicity of the selected eigenvalues.

\paragraph{Zero-score boundary classes are homogeneous.}
Let
\[
 h(x)=\sqrt{b/a}\,\frac{g(x)}{f(x)},\qquad Z_\pm=\{h=\pm1\}.
\]
Suppose $Z=Z_+$ or $Z_-$ has positive measure. By \eqref{eq:weighted-local-ellipse},
$f$ and $g$ are constant on $Z$, with $f_Z>0$.
For $x\in Z$, the threshold \eqref{eq:weighted-local-threshold} determines its
entire row outside $Z$, independently of $x$: a zero score there would
require the other endpoint to have the same value $h=\pm1$ and hence
belong to $Z$. The eigenfunction equation for $f$ now shows that
$\int_ZW(x,y)\,dy$ is constant on $Z$.

Let $\delta\in[0,1]$ be the average value on $Z\times Z$.
Replacing that block by the constant $\delta$ preserves both
selected eigenfunction equations. The actual extreme eigenvalues
therefore dominate $(\mu,\tau)$, and maximality and strict increase of
$F$ force equality.

If $0<\delta<1$, take disjoint subsets $A,B\subseteq Z$ of equal
positive measure and change the block by
\[
 \eta\bigl(\one_{A\times A}-\one_{B\times B}\bigr),
 \qquad 0<\eta<\min\{\delta,1-\delta\}.
\]
Both selected Rayleigh values are unchanged because $f,g$ are constant
on $Z$. Strict increase and maximality again force the actual extreme
values to remain $(\mu,\tau)$, so equality in the Rayleigh principle
forces the same $f$ to remain a Perron eigenfunction. But the change in
$T_Wf$ is the nonzero function
$\eta f_Z|A|(\one_A-\one_B)$, a contradiction.
Thus $\delta\in\{0,1\}$. Since the original block takes values in
$[0,1]$ and has that average, it was already constant almost everywhere.

It follows that there is a partition into three homogeneous classes:
\begin{itemize}
\item $C$ contains $\{|h|<1\}$ and whichever of $Z_+,Z_-$ have
internal value one;
\item $I_+$ contains $\{h>1\}$ and $Z_+$ if its internal value is zero;
\item $I_-$ contains $\{h<-1\}$ and $Z_-$ if its internal value is zero.
\end{itemize}
The class $C$ is a clique; $I_+,I_-$ are independent and completely
joined to each other. Zero-score blocks between different classes may
still have fractional values. They need not be changed.

\paragraph{Cloning preserves the spectral pair at a global $F$-maximum.}
On a homogeneous class $U$ of internal value $c\in\{0,1\}$, choose
representatives from a common full-measure set where the eigenfunction
equations hold, with new masses preserving the mass of
$U$ and the two moments $\int_U f^2$, $\int_Ug^2$. Clone their feature
values and adjacency rows to the complement, retaining internal value $c$.
If their first moments change by $\delta_f,\delta_g$, the new test
Rayleigh values are
\begin{equation}\label{eq:clone}
 \ip{f'}{T_{W'}f'}=\mu+c\delta_f^2,
 \qquad \ip{g'}{T_{W'}g'}=-\tau+c\delta_g^2.
\end{equation}
For completeness, for either eigenfunction $r$ with eigenvalue $\lambda$,
write $m=\int_Ur$ and $m'=\int_Ur'$. The eigenfunction equation at a
representative $u$ gives external contribution $\lambda r(u)-cm$.
The new two cross contributions are therefore
$2\lambda\int_Ur^2-2cmm'$, and the new internal contribution is
$c(m')^2$. Comparing with the old value leaves $c(m'-m)^2$.

By \eqref{eq:weighted-local-ellipse}, the moment pairs $(f^2,g^2)$ lie on an affine
line. Carath\'eodory's theorem~\cite{Rockafellar} therefore supplies two representatives
for each independent class. Both test Rayleigh values are unchanged,
so the actual pair dominates $(\mu,\tau)$. Strict increase and maximality
of $F$ force equality, and the test functions remain extreme eigenfunctions.

On $C$, use the moment map $(f^2,g^2,g)$, whose affine dimension is at
most two. Three representatives preserve these moments, so
$\delta_g=0$. Equation \eqref{eq:clone} gives an actual pair at least
$(\mu+\delta_f^2,\tau)$. Again maximality forces $\delta_f=0$ and
preserves the exact extreme eigenvalues and their eigenfunctions.

Compress the three classes successively. The ellipse and eigenfunction
equations survive each compression. All internal blocks are homogeneous,
and copying finitely many representatives on each class makes every
cross block constant. Thus the resulting graphon has at most
\[
 3+2+2=7
\]
parts and the original pair. No threshold replacement on zero-score
cross blocks is needed; these blocks are allowed to remain fractional.
\end{proof}

\subsection{Strict scores}
For nonlinear objectives, the following quantitative Rayleigh bound
will exclude zero-score blocks.

\begin{lemma}[A quantitative Perron improvement]\label{lem:gain}
Let $W,B$ be graphons, let $f$ be a unit Perron eigenfunction of $W$
with eigenvalue $\mu$, and put
\[
 E=T_B-T_W,\qquad \alpha=\ip f{Ef},\qquad h=Ef-\alpha f.
\]
Then
\[
 \mu(B)\ge\mu+\alpha+\frac14\norm h_2^2.
\]
\end{lemma}
\begin{proof}
We have $h\perp f$, $T_Bf=(\mu+\alpha)f+h$,
$\norm{T_B}\le1$, and
$\norm h_2\le\norm E\le\norm{B-W}_{L^2}\le1$.
Testing the Rayleigh quotient with $f+h/2$ gives
\begin{align*}
 \mu(B)&\ge
 \frac{\mu+\alpha+\norm h_2^2+\tfrac14\ip h{T_Bh}}
      {1+\tfrac14\norm h_2^2}\\
 &\ge\mu+\alpha+
 \frac{(3/4-(\mu+\alpha)/4)\norm h_2^2}
      {1+\tfrac14\norm h_2^2}
 \ge\mu+\alpha+\frac14\norm h_2^2.
\end{align*}
Here $\mu+\alpha=\langle f,T_Bf\rangle\le1$ and $\norm h_2\le1$.
\end{proof}

\begin{lemma}[No zero-score active block]\label{lem:spread-strict}
Let $W$ be a step graphon attaining the unrestricted maximum of
$F(\mu,\tau)$, where $F\in C^2$ has positive partial derivatives.
Suppose its Perron function $f$ is positive almost everywhere and its
least eigenvalue is negative. For the associated unit eigenfunctions
$f,g$, set $a=F_x(\mu,\tau)$, $b=F_y(\mu,\tau)$.
Then no active block has score $af_if_j-bg_ig_j=0$.
In particular, every active block has value zero or one.
\end{lemma}
\begin{proof}
The eigenfunctions are constant on each part, since their eigenvalues
are nonzero. Suppose types $i,j$ have zero score. For $i\ne j$, choose
subsets $U,V$ of these types of common measure $\varepsilon>0$.
Change the graphon by
\[
 \delta W=\sigma c(\one_{U\times V}+\one_{V\times U}),
\]
where $c>0$ is fixed and $\sigma\in\{1,-1\}$ is chosen so the change
stays in $[0,1]$. This is always possible because the original block
is constant. Define
\[
 \alpha=\ip f{T_{\delta W}f},\qquad
 \beta=-\ip g{T_{\delta W}g}.
\]
Then $\alpha,\beta=O(\varepsilon^2)$ and
\[
 a\alpha+b\beta=0,
\]
while, writing $h=T_{\delta W}f-\alpha f$,
\[
 \norm h_2^2
 =c^2(f_i^2+f_j^2)\varepsilon^3
   -4c^2f_i^2f_j^2\varepsilon^4.
\]
Its leading coefficient is positive. Lemma~\ref{lem:gain} and the
Rayleigh principle for $g$ give
\[
 \mu(W+\delta W)\ge\mu+\alpha+\tfrac14\norm h_2^2,
 \qquad \tau(W+\delta W)\ge\tau+\beta.
\]
Monotonicity of $F$ and Taylor expansion therefore yield
\begin{align*}
 F(\mu(W+\delta W),\tau(W+\delta W))
 &\ge F(\mu+\alpha+\tfrac14\norm h_2^2,\tau+\beta)\\
 &=F(\mu,\tau)+\frac a4\norm h_2^2+O(\varepsilon^4)
 >F(\mu,\tau)
\end{align*}
for small $\varepsilon$, a contradiction.
If $i=j$, use $\delta W=\sigma c\one_{U\times U}$ with $|U|=\varepsilon$.
Now $\alpha=\sigma c f_i^2\varepsilon^2$,
$\beta=-\sigma c g_i^2\varepsilon^2$, and
$\norm h_2^2=c^2f_i^2\varepsilon^3-c^2f_i^4\varepsilon^4$;
the same proof applies. The threshold rule then forces binary block values.
\end{proof}

\subsection{Inertia and simplicity}
For a symmetric matrix, $n_+$ denotes the number of positive eigenvalues,
counting multiplicity. Invertible real congruence preserves inertia.
A type is active if its part has positive mass. Twins have identical
complete rows, including diagonal entries, and may be merged.
The active support is connected: if the selected extrema arise in
different components, $\mu+2\tau\le1$; if both arise in one proper
component, normalizing that component increases both coordinates.
Thus its Perron eigenvalue is simple.

\begin{lemma}\label{thm:variation}
At a step maximizer as above, with the ellipse identity and $f_i>0$,
the score matrix
\[
 K_{ij}=(af_if_j-bg_ig_j)_+
\]
has at most two positive eigenvalues.
\end{lemma}
\begin{proof}
Let $w_i>0$ be the masses. Consider a mass variation $w+\varepsilon\eta$
with
\[
 \sum_i\eta_i f_i^2=\sum_i\eta_i g_i^2=0.
\]
The ellipse $a\mu f_i^2+b\tau g_i^2=a\mu+b\tau$ implies
$\sum_i\eta_i=0$, so both signs of sufficiently small $\varepsilon$
are feasible and the unchanged feature values remain unit functions.
Write $M_f=(A_{ij}f_if_j)$ and $M_g=(A_{ij}g_ig_j)$.
The eigenfunction equations give the exact Rayleigh expansions
\[
 R_f(\varepsilon)=\mu+\varepsilon^2\eta^TM_f\eta,
 \qquad R_\tau(\varepsilon)=\tau-\varepsilon^2\eta^TM_g\eta.
\]
Both first derivatives vanish separately. Hence the second derivatives of
$F$ make no contribution at order $\varepsilon^2$, and global frame
optimality gives
\[
 0\ge a\eta^TM_f\eta-b\eta^TM_g\eta=\eta^TK\eta.
\]
Here $A_{ij}(af_if_j-bg_ig_j)=(af_if_j-bg_ig_j)_+$ by the threshold
rule, including zero scores. The common nullspace of the two moment
constraints has codimension at most two. Any positive subspace of $K$
of dimension at least three would intersect it nontrivially, a contradiction.
\end{proof}
\begin{lemma}[Simplicity of the selected eigenvalues]\label{lem:spread-simple}
Both selected extreme eigenvalues of the connected step maximizer
under consideration are simple.
\end{lemma}
\begin{proof}
The Perron eigenvalue is simple by connectedness. If two orthonormal
least eigenfunctions $g_1,g_2$ existed, apply the ellipse identity to
$g_1,g_2$, and $(g_1+g_2)/\sqrt2$, keeping the Perron function fixed.
The identities give $g_1^2=g_2^2$ and $g_1g_2=0$ almost everywhere,
contradicting their unit norms.
\end{proof}
\section{Finite templates for a maximizer}\label{sec:templates}
\subsection{Six seven-part patterns}
Fix a maximizer with $\mu+2\tau>1$, and write
$a=F_\mu$, $b=F_\tau$, $s=a/(a+b)\in(0,1)$ at its pair.
All threshold and stationarity equations use this fixed value of $s$.
Use the partition $C,I_+,I_-$ from Proposition~\ref{thm:spread}. After
compression there are at most three central clique parts, two positive
independent parts, and two negative independent parts. The two independent
sides are completely joined. Within each side order the types by increasing
$\sqrt{1-s}|g|/(\sqrt s\,f)$; all denominators are positive. A central type with $g=0$ is adjacent
to both sides by the strict threshold rule. Every central adjacency row
therefore belongs to the following list:
\begin{equation}\label{eq:five-central-rows}
 R=\begin{pmatrix}
 0&0&1&1\\
 1&0&1&1\\
 1&1&1&1\\
 1&1&1&0\\
 1&1&0&0
 \end{pmatrix}.
\end{equation}
The first two columns correspond to $I_+$ and the last two to $I_-$.
Repeated central rows are twins and may be merged. There are thus at
most three distinct rows of $R$; fewer than three can be padded with
zero-mass types. Exchanging the independent sides identifies the row
labels $1\leftrightarrow5$, $2\leftrightarrow4$, $3\leftrightarrow3$.
Representatives of the ten three-element subsets are
\[
 \mathcal S=\{123,124,125,134,135,234\}.
\]
For $S\in\mathcal S$, let $R_S$ consist of the corresponding rows and put
\begin{equation}\label{eq:six-templates}
 H_S=\begin{pmatrix}J_3&R_S\\R_S^T&T\end{pmatrix},\qquad
 T=\begin{pmatrix}0_2&J_2\\J_2&0_2\end{pmatrix}.
\end{equation}
Every compressed support is a principal support of one of these six
matrices. Only this containment will be needed.

\subsection{Forbidden supports and two five-part templates}
For the active feature pairs of a maximizing step graphon, Lemma~\ref{thm:variation} gives
\begin{equation}\label{eq:spread-index-two}
 n_+\bigl([(sf_if_j-(1-s)g_ig_j)_+]\bigr)\leq2.
\end{equation}
Part masses enter by a positive diagonal congruence and do not change
this inertia assertion. By Lemma~\ref{lem:spread-strict}, set
$h_i=\sqrt{1-s}g_i/(\sqrt s\,f_i)$ and divide out the positive factors
$\sqrt s\,f_i$. The score kernel is congruent to
\begin{equation}\label{eq:normalized-spread-score}
 L_{ij}=(1-h_ih_j)_+.
\end{equation}
On clique types $|h_i|<1$; on independent types $|h_i|>1$.

\begin{lemma}[Three forbidden supports]\label{lem:forbidden-spread}
An extremal threshold support contains none of the following induced
patterns:
\[
 F_1=\begin{pmatrix}
 1&1&0&0&1\\1&1&1&0&1\\0&1&0&0&1\\0&0&0&0&1\\1&1&1&1&0
 \end{pmatrix},\qquad
 F_2=\begin{pmatrix}
 1&1&1&0&1\\1&1&1&1&1\\1&1&0&0&1\\0&1&0&0&1\\1&1&1&1&0
 \end{pmatrix},
\]
\[
 F_3=\begin{pmatrix}
 1&1&1&0&0\\1&1&1&1&0\\1&1&1&1&1\\0&1&1&0&0\\0&0&1&0&0
 \end{pmatrix}.
\]
Each would give at least three positive eigenvalues in the score kernel.
\end{lemma}
\begin{proof}
We use the elementary inertia rule for
$\left(\begin{smallmatrix}C&E\\E^T&0_r\end{smallmatrix}\right)$
when $E$ has column rank $r$: its inertia is $(r,r,0)$ plus the inertia of
the restriction of $C$ to $\ker E^T$. This follows by a change of basis
and elimination of the $r$ paired positive and negative directions.

For $F_1$, choose vertices $3,4$ as the zero block. The cross block has
rank two, and its kernel on the remaining three coordinates is the
direction supported on vertex $1$. Its quadratic form is positive
because vertex $1$ is a clique type. For $F_3$, use vertices $4,5$;
the same argument again leaves the positive direction at vertex $1$.

For $F_2$, use vertices $3,4$ as the zero block. Their cross block to
vertices $1,2,5$ has rank two. These independent types have the same
sign; reverse $g$ if needed so that $h_3,h_4>1$ and $h_5<-1$.
For a nonzero vector $\ell=(\ell_1,\ell_2,\ell_5)\in\ker E^T$, put
$\sigma_0=\ell_1+\ell_2+\ell_5$ and
$\sigma_1=h_1\ell_1+h_2\ell_2+h_5\ell_5$. Since vertex $3$ is adjacent
to all of $1,2,5$, the first kernel equation is $\sigma_0=h_3\sigma_1$.
On these three coordinates, the score matrix is
$J-hh^T+\diag(0,0,h_5^2-1)$. Its quadratic form is therefore
\[
 (h_3^2-1)\sigma_1^2+(h_5^2-1)\ell_5^2>0.
\]
Here $\ell_5\ne0$, since otherwise the column for vertex $4$ forces
$\ell_2=0$ and the column for vertex $3$ then forces $\ell_1=0$.
In all three cases the inertia rule yields three positive directions,
contrary to \eqref{eq:spread-index-two}.
\end{proof}

\begin{proposition}[Two five-part templates]\label{thm:five-spread}
A smooth increasing-objective maximizer with $\mu+2\tau>1$ has a
binary maximizing representative whose active support is a principal
support of one of the following matrices:
\begin{equation}\label{eq:two-five-templates}
 G_1=\begin{pmatrix}
 1&1&1&0&1\\1&1&1&1&0\\1&1&0&0&1\\0&1&0&0&1\\1&0&1&1&0
 \end{pmatrix},\qquad
 G_2=\begin{pmatrix}
 1&1&1&0&1\\1&1&1&1&1\\1&1&1&1&0\\0&1&1&0&1\\1&1&0&1&0
 \end{pmatrix}.
\end{equation}
\end{proposition}
\begin{proof}
Take all nonempty principal supports of the six matrices
\eqref{eq:six-templates}, merge identical rows, and discard disconnected
patterns. Up to permutations, there are the 22 patterns in
Appendix~\ref{app:supports}, Table~\ref{tab:spread-supports}. This is a finite binary-matrix check:
each of the six matrices has $2^7-1$ nonempty supports; on each support
retain one representative of each identical row and identify matrices
under simultaneous row and column permutations. The table records every
result and an exclusion or containment certificate.

Every six- or seven-part pattern contains one of $F_1,F_2,F_3$.
Among five-part patterns, the only survivors are $G_1,G_2$.
Every smaller connected pattern is a principal support of $G_1$.
Apply Lemmas~\ref{lem:spread-strict} and
\ref{lem:forbidden-spread}. Zero masses include all surviving smaller
supports. This proves the stated containment.
\end{proof}

\begin{proposition}[Smooth three-part reduction]
\label{s9completion:update:three-part-reduction}
If a global maximum of $F(\mu,\tau)$ satisfies $\mu+2\tau>1$, it has
a binary maximizing representative with at most three parts and the
same pair. Up to twins and relabeling, its nontrivial three-part
patterns are $H,P$, and
\[
 Q=\begin{pmatrix}1&1&0\\1&1&1\\0&1&0\end{pmatrix}.
\]
The two-part patterns are complete bipartite and split, with their
degenerations.
\end{proposition}
The proof in Appendix~\ref{app:five-three} uses two local spectral
facts. For both five-part patterns and three four-part supports,
there is a mass direction $h$ with $\mu_h=\tau_h=0$ and
$(s\mu+(1-s)\tau)_{hh}>0$. For the last four-part support, one can
decrease total unnormalized mass at fixed $\mu/\tau$, improving both
coordinates. The same local facts apply to all the present nonlinear objectives.

\section{The complete feasible region}\label{sec:domain}\label{sec:families}
The structural reduction leaves a short list of boundary families.
We first describe their radial envelope, then prove that it determines
every feasible pair. The family-elimination and algebraic details are
in Appendix~\ref{app:domain-details}; the further assertions on
nonconvexity, algebraicity, and the sharp part bound are proved in
Appendix~\ref{app:domain-properties}.

\subsection{Boundary families and their radial envelope}
For a smooth increasing objective with maximizing pair
$\mu+2\tau>1$, Proposition~\ref{s9completion:update:three-part-reduction}
and Lemma~\ref{lem:families} give a maximizing representative in the
balanced-$H$ or $P$ family, or a two-part degeneration.
At a fixed ratio $k=\mu/\tau>1$, divide the masses by $\tau$ so
that the selected eigenvalues become $k,-1$. If their new total mass
is $v$, normalization gives $(\mu,\tau)=(k/v,1/v)$.
Thus minimizing total mass improves both coordinates.

The balanced-$H$ pair satisfies
\begin{equation}\label{eq:Hconic}
 (1-\mu)(\mu+\tau)=2\tau^2,
 \qquad n_H(k)=k+\frac2{k+1}.
\end{equation}
and is realized by the masses
\begin{equation}\label{eq:Hmasses}
 \left(1-\frac2{n_H(k)},\frac1{n_H(k)},\frac1{n_H(k)}\right).
\end{equation}
For the path family the unnormalized masses are
\begin{equation}\label{eq:path-parameterization}
 X=\frac{k-1}{1-u},\qquad
 Y=\frac{(k-u)(1-ku)}{k-1},\qquad
 Z=\frac{k(k-1)u}{(k-u)(1-ku)},\quad 0\le u<1/k.
\end{equation}
Their sum is $N(k,u)$ from \eqref{eq:domain-N}, and their selected
eigenvalues are $k,-1$. By Lemma~\ref{prop:path-convex}, the radial
minimum
\[
 n_P(k)=\min_{0\le u<1/k}N(k,u)
\]
has a unique minimizer: $u(k)>0$ for $1<k<k_*$ and $u=0$ for
$k\ge k_*$. In the latter case $n_P(k)=n_S(k)=k+1/(k-1)$,
and the split masses are
\begin{equation}\label{eq:Smasses}
 \left(\frac{k-1}{n_S(k)},\frac{k}{(k-1)n_S(k)}\right),
 \qquad A_S=\begin{pmatrix}1&1\\1&0\end{pmatrix}.
\end{equation}
The split pair satisfies
\begin{equation}\label{eq:Sconic}
 (1-\mu)(\mu-\tau)=\tau^2.
\end{equation}
The calculations establishing these parametrizations and the path
minimum are given in Appendix~\ref{app:domain-radial}.

\begin{lemma}[The unique join--path intersection]\label{lem:cross}
There is exactly one $k_c>1$ such that $n_P(k_c)=n_H(k_c)$.
It is the unique root with $k>1$ of \eqref{eq:domain-R}, and
\[
 n_P(k)>n_H(k)\quad(1<k<k_c),\qquad
 n_P(k)<n_H(k)\quad(k>k_c).
\]
\end{lemma}

The elimination and sign argument are given in
Appendix~\ref{app:domain-crossing}. Consequently the outer radial
mass is exactly $\rho(k)=\min\{n_H(k),n_P(k)\}$ for $k>1$,
with the three pieces stated in \eqref{eq:domain-n}.

\begin{lemma}[Monotonicity of the outer curve]\label{lem:monotone}
The curve
\[
 C(k)=\left(\frac{k}{\rho(k)},\frac1{\rho(k)}\right),\quad 1\le k<\infty,
\]
is continuous, with first coordinate strictly increasing and second
coordinate strictly decreasing. Its endpoints are $(1/2,1/2)$ and
$(1,0)$, the latter understood as a limit.
\end{lemma}

\begin{proof}
On the join and split pieces, direct differentiation gives
$\rho'>0$ and $\rho-k\rho'>0$. On the path piece these inequalities
follow from Lemma~\ref{lem:path-strict-convex} in
Appendix~\ref{app:domain-shape}. Therefore
\[
 \frac{d}{dk}\frac{k}{\rho(k)}
 =\frac{\rho-k\rho'}{\rho^2}>0,
 \qquad
 \frac{d}{dk}\frac1{\rho(k)}=-\frac{\rho'}{\rho^2}<0.
\]
The pieces agree at $k_c,k_*$, and their endpoint limits follow from
the explicit formulas.
\end{proof}

\subsection{Proof of the domain theorem}
\begin{proof}[Proof of Theorem~\ref{thm:domain}]
First every claimed point is feasible. At each $k\ge1$, the point
$C(k)$ is realized by \eqref{eq:Hmasses}, the $P$-graphon with
masses $(X,Y,Z)/N$, or \eqref{eq:Smasses}, according to the piece
in \eqref{eq:domain-n}. At $k=1$ use the equal-part complete bipartite
graphon. For $0<t\le1/\rho(k)$, multiply this binary graphon by
$\alpha=t\rho(k)\in(0,1]$. Its spectral pair becomes $(kt,t)$,
with the same partition. Constant graphons realize $(m,0)$.

Conversely, let $(m,t)$ be feasible, with $t>0$, and put $k=m/t$.
If $k=1$, Lemma~\ref{lem:basic-bounds} gives
$t\le1/2=1/\rho(1)$. For $k>1$ and $m+t\le1$, we have
$t\le1/(k+1)\le1/\rho(k)$ because
$\rho(k)=\min(n_H(k),n_P(k))\le n_H(k)\le k+1$.
It remains to consider $m+t>1$.

For positive integers $j$, maximize
\[
 F_j(x,y)=-e^{j(m-x)}-e^{j(t-y)}
\]
over all graphons. Graphon compactness and spectral continuity give
a maximum. Since the input pair has value $-2$, every maximizing pair
$(\mu_j,\tau_j)$ satisfies
\begin{equation}\label{eq:penalty}
 \mu_j\ge m-\frac{\log2}{j},\qquad
 \tau_j\ge t-\frac{\log2}{j}.
\end{equation}
Thus $\mu_j+\tau_j>1$ for all sufficiently large $j$.
Proposition~\ref{s9completion:update:three-part-reduction} and Lemma~\ref{lem:families} give a maximizing
representative in the balanced-$H$, $P$, or split family. The complete
bipartite and constant degenerations cannot have $\mu+\tau>1$.
For a $P$ representative, minimizing $N$ at its ratio can only improve
both coordinates, and is forced by strict increase of $F_j$.
Lemma~\ref{lem:cross} then removes the worse of $H$ and $P$ at that
ratio. Consequently the maximizing pair lies on $C$.

The closure of $C$ is compact. Along a subsequence of these pairs,
\eqref{eq:penalty} therefore gives a point of the closed outer curve
dominating $(m,t)$ coordinatewise. By Lemma~\ref{lem:monotone}, no
point of this curve can dominate a point strictly above $C(k)$ on
the ray of ratio $k$: a smaller curve parameter has first coordinate
less than $k/\rho(k)$, while a larger one has second coordinate less
than $1/\rho(k)$. Hence $t\le1/\rho(k)$, proving necessity.

The remaining assertions of Theorem~\ref{thm:domain} are proved
in Appendix~\ref{app:domain-properties}.
\end{proof}

This proof supplies a direct construction of every feasible point.
In particular, after finding $k$ and the appropriate binary boundary
graphon, only a common multiplication of its block values is needed.
One does not have to interpolate between distinct graphons or add
isolated parts.

For a Cartesian description of the boundary, set
\[
 n_c=k_c+\frac2{k_c+1},\qquad
 (\mu_c,\tau_c)=\left(\frac{k_c}{n_c},\frac1{n_c}\right),
 \qquad
 (\mu_*,\tau_*)=
 \left(\frac{1+\sqrt3}{3},\frac{\sqrt3-1}{3}\right).
\]
Then
\begin{equation}\label{eq:hypograph}
 \boxed{\Gamma=\{(\mu,\tau):0\le\mu\le1,\ 0\le\tau\le B(\mu)\},}
\end{equation}
where
\begin{equation}\label{eq:B}
 B(\mu)=\begin{cases}
 \mu,&0\le\mu\le\tfrac12,\\[1mm]
 \dfrac{1-\mu+\sqrt{(1-\mu)(1+7\mu)}}4,
       &\tfrac12\le\mu\le\mu_c,\\[2mm]
 B_P(\mu),&\mu_c\le\mu\le\mu_*,\\[1mm]
 \dfrac{\mu-1+\sqrt{(1-\mu)(1+3\mu)}}2,
       &\mu_*\le\mu\le1.
 \end{cases}
\end{equation}
The middle function has the unique parametrization
\begin{equation}\label{eq:patharc}
 \bigl(\mu,B_P(\mu)\bigr)=
 \left(\frac{k}{N(k,u(k))},\frac1{N(k,u(k))}\right),
 \qquad k_c\le k\le k_*.
\end{equation}
For each $\mu$ in the middle interval, monotonicity determines a
unique $k$, and strict convexity determines a unique $u(k)$.
Thus the prescription requires no remaining maximization or ambiguity
between algebraic branches.

The expressions for $B$ follow by solving the conics
\eqref{eq:Hconic} and~\eqref{eq:Sconic}; the unique path
parametrization follows from Lemma~\ref{lem:monotone}.

\section{Weighted spread from the domain boundary}\label{sec:comparison}
Theorem~\ref{thm:domain} turns the graphon optimization into the
supporting-line problem
\begin{equation}\label{eq:support-boundary}
 m(s)=\max_{1\le k\le\infty}\frac{sk+1-s}{\rho(k)},\qquad0<s<1,
\end{equation}
where $k=\infty$ denotes $(\mu,\tau)=(1,0)$.
The endpoints are $m(0)=1/2$ and $m(1)=1$ by
Lemma~\ref{lem:basic-bounds}. Also, $m$ is convex as a maximum of
affine functions of $s$, and nondecreasing because $\mu\ge\tau$.

\subsection{Supporting lines and the unique coexistence weight}
For a smooth radial mass function $v(k)$, put
$E_v=v-(k-1)v'$ and $\Sigma_v=v'/E_v$. On each boundary arc,
$E_v>0$ and
\begin{equation}\label{eq:normal-calculus}
 \frac{d}{dk}\frac{sk+1-s}{v(k)}
 =\frac{E_v}{v^2}(s-\Sigma_v),
 \qquad \Sigma_v'=\frac{vv''}{E_v^2}>0.
\end{equation}
Here the path signs follow from Lemma~\ref{lem:path-strict-convex};
the conic signs follow by differentiation. Thus each arc has a unique
supporting point. In particular,
\begin{equation}\label{eq:boundary-normals}
 \Sigma_H(k)=\frac{k^2+2k-1}{k^2+6k+1},\qquad
 \Sigma_S(k)=\frac{k(k-2)}{k^2-1}.
\end{equation}
The endpoint normals are $\Sigma_H(1)=1/4$ and
$\Sigma_P(k_*)=\Sigma_S(k_*)=1/2$. The join contact stays at
$k=1$ until $s=1/4$, while the path contact reaches the split
endpoint at $s=1/2$.
Write $\sigma_P=\Sigma_P(k_c)$ and $\sigma_H=\Sigma_H(k_c)$.
Corollary~\ref{cor:nonconvex} gives
\begin{equation}\label{eq:junction-normals}
 \frac13<\sigma_P<\frac5{11}<\sigma_H<\frac12.
\end{equation}

Let $A(s)$ be the support value of the join arc $1\le k\le k_c$,
and $D(s)$ that of the remaining boundary $k_c\le k\le\infty$.
For $s\le\sigma_P$, $D$ is attained at the junction and $A>D$.
For $s\ge\sigma_H$, $A$ is attained there and $D>A$.
Between these weights the unique contacts satisfy
$\mu_A<\mu_c<\mu_D$. With $r=s/(1-s)$, the normalized
supports maximize $r\mu+\tau$, so
\[
 \frac{d}{dr}\left(\frac{D(s)-A(s)}{1-s}\right)
 =\mu_D-\mu_A>0.
\]
The difference changes sign exactly once. This defines the unique
coexistence weight $s_0\in(\sigma_P,\sigma_H)$.
Since $A(5/11)=G(5/11)$ and $m\ge S$, the exact comparison
$S(5/11)>G(5/11)$ from Appendix~\ref{app:support-details} gives
$s_0<5/11$; the lower bound $s_0>1/3$ follows from
\eqref{eq:junction-normals}.

Before coexistence the maximizing join point lies on the actual
boundary, giving $m=G$. Afterwards the maximizing point lies on the
path arc until its normal reaches $1/2$, then on the split arc.
Every omitted point of either full family is dominated at its ratio
by a point of the outer envelope, so the path value there is $P_*$.
The domination is strict away from the junction and degenerate endpoints;
hence $G=P_*$ in $(1/4,1/2)$ occurs only at $s_0$.
The conic normal equations give the values $G,S$ and masses $c_H,c_S$
in Section~\ref{sec:intro}; their substitutions are recorded in
Appendix~\ref{app:support-details}. This proves the four regimes in
\eqref{eq:main-phase-value}.

\subsection{Computing the path and the transition derivatives}
\begin{theorem}[Unique inverse on the path arc]\label{thm:path-unique-inverse}
Write $n(k)=N(k,u(k))$ on $[k_c,k_*]$, and define
\begin{equation}\label{eq:path-T-inverse}
 E(k)=n(k)-(k-1)n'(k),\qquad \Sigma(k)=\frac{n'(k)}{E(k)}.
\end{equation}
For $s_0\le s<1/2$, there is a unique $k(s)\in(k_c,k_*)$ with
$\Sigma(k(s))=s$. Within the fixed labeling of $P$, the unique
maximizing mass vector is $(X,Y,Z)/N$ at $k=k(s)$ and $u=u(k(s))$,
and
\begin{equation}\label{eq:path-value-unique}
 P_*(s)=\frac1{E(k(s))}.
\end{equation}
The value is analytic and strictly convex on $(s_0,1/2)$; at $1/2$
the path tends to the split masses $(2/3,1/3,0)$.
\end{theorem}
\begin{proof}
Equation~\eqref{eq:normal-calculus} gives the unique contact ratio;
the strict radial minimum gives the unique masses. Substituting the
stationarity equation into $(sk+1-s)/n$ gives $1/E$.
Regularity and the endpoint limit follow from
Appendix~\ref{app:support-details}.
\end{proof}

At a unique contact, the envelope derivative is $m'(s)=\mu-\tau$.
At $s_0$, the two contacts have $\mu_H<\mu_c<\mu_P$, and equality
of their supporting values gives
\[
 m'_+(s_0)-m'_-(s_0)
 =\frac{\mu_P-\mu_H}{1-s_0}>0.
\]
The other transitions are continuous degenerations, with
\[
 m(1/4)=\tfrac12,\quad m'(1/4)=0,\qquad
 m(1/2)=\tfrac1{\sqrt3},\quad m'(1/2)=\tfrac23.
\]
These arguments prove the value and attaining-family claims of
Theorem~\ref{thm:main}. Section~\ref{sec:prelim} gives its finite-order
asymptotic statement, and Corollary~\ref{cor:sharp-three-parts}
proves the sharp part bound.

\section{The finite bipartite consequence}\label{sec:finite-bipartite}
\begin{corollary}\label{thm:finite-endpoint}
Every simple graph of order $n$ satisfies
$\lambda_1(G)-3\lambda_n(G)\le2n$. Equality holds precisely when
$n$ is even and $G\cong K_{n/2,n/2}$. More generally the inequality
and equality characterization in Theorem~\ref{thm:bipartite} hold
for every $0\le s\le1/4$.
\end{corollary}
\begin{proof}
The adjacency graphon has pair
$(\lambda_1(G)/n,-\lambda_n(G)/n)$ when $G$ has an edge; the empty
graph is immediate. Apply the supporting-line value $m(1/4)=1/2$.
For $0\le s\le1/4$, the unique maximizing spectral pair is
$(1/2,1/2)$: the join arc supports there, and all later arcs lie
strictly below its supporting line. Lemma~\ref{lem:basic-bounds}
then identifies the equality graphon as balanced complete bipartite.
Equivalently, in the finite proof of that lemma equality in
$-\lambda_n\le n/2$ forces the positive and negative eigenvector
supports to have $n/2$ vertices each, constant magnitudes, all cross
edges, and no same-sign edges. This gives exactly $K_{n/2,n/2}$.
\end{proof}

\section{Further questions}
The remaining questions are to classify all maximizing graphons in the
two middle weighted-spread ranges, characterize all graphons realizing
each curved boundary point, express the path value more simply directly
in $s$, isolate $s_0$ by a single polynomial, and identify the exact
finite-order extremizers. The outer spectral boundary is fully determined here; the arguments
do not classify all graphons realizing each of its points.

\subsection*{Acknowledgement}
The authors acknowledge the use of ChatGPT (OpenAI) for assistance with
mathematical exploration, computational checks, preparation of figures,
and drafting and editing the manuscript.

\appendix
\section{Proof of the five-to-three-part reduction}\label{app:five-three}
\subsection{Mass derivatives}
By Lemma~\ref{lem:spread-simple}, the following simple-eigenvalue
formulas apply at every global maximizer on its positive-mass face.
For $Q=Q_A(w)$ with $w_i>0$, let $\lambda_j$ be a simple eigenvalue and
$v_j$ a unit eigenvector. Differentiation gives
\begin{align}
 \partial_{w_i}\lambda_j
   &=\lambda_j\frac{(v_j)_i^2}{w_i},\label{eq:spread-mass-gradient}\\
 D^2\lambda_j[h,h]
   &=2\sum_{k\ne j}\frac{\lambda_j\lambda_k}{\lambda_j-\lambda_k}
       \left(\sum_i\frac{h_i}{w_i}(v_j)_i(v_k)_i\right)^2.
       \label{eq:spread-mass-hessian}
\end{align}
For the second formula differentiate
$Q'=\tfrac12(D_{h/w}Q+QD_{h/w})$, use the standard second derivative
of a simple symmetric eigenvalue, and combine its $Q''$ and
eigenvector terms. Freeze $s=F_\mu/(F_\mu+F_\tau)$ at the
maximizing pair. Mass stationarity of $F$ is then stationarity of
$\Phi_s=s\mu-(1-s)\nu$. For this linear functional, homogeneity
identifies the Lagrange multiplier: with unit quotient eigenvectors
$u,v$ and normalized total mass one, we obtain
\begin{equation}\label{eq:spread-mass-stationarity}
 s\mu\frac{u_i^2}{w_i}-(1-s)\nu\frac{v_i^2}{w_i}
       =s\mu-(1-s)\nu\quad\text{for every active }i.
\end{equation}
For second variations of $F$, its full Hessian must also be included
unless the first derivatives of both selected eigenvalues vanish.
The local directions below have exactly this property. The stationarity
equations apply on every positive-mass face, not just the full simplex.

\subsection{A local mass variation}

\begin{proposition}\label{s9completion:update:join-exclusion}
For each of the supports
\[
 G_1,\quad G_2,\quad G_1[1234],\quad G_1[1345],\quad G_1[1235],
\]
a positive-mass stationary point of $\Phi_s=s\mu+(1-s)\tau$
with simple extreme eigenvalues and strict threshold-compatible
eigenfunctions has a tangent $h$ satisfying
$\mu_h=\tau_h=0$ and $(\Phi_s)_{hh}>0$.  In particular, such a point is not a local maximum.
\end{proposition}
\begin{proof}
\leavevmode\par
At a stationary point as in the statement, choose weighted-unit
eigenfunctions $f>0,g$ satisfying
\[
 A_{ij}=1\quad\Longleftrightarrow\quad sf_if_j-(1-s)g_ig_j>0,
 \qquad
 \sum_iw_if_i^2=\sum_iw_ig_i^2=1.
\]
Write the two extreme eigenvalues as $\mu$ and $-\tau$, with $\tau>0$.
Scale the masses once by $1/\tau$ and renormalize $f,g$ in the new
weighted inner product.  The extreme eigenvalues at the base point are
then $k=\mu/\tau$ and $-1$.  All subsequent variations preserve the new
total mass; the scaling factor is held fixed, and the negative eigenvalue
may vary. For the linear functional $\Phi_s$, this fixed rescaling
preserves stationarity and the signs of tangent second derivatives.  Each support is connected and has a positive clique
part, so $k>1$ by Perron--Frobenius.

The mass derivative formula for a weighted-unit eigenfunction $r$ is
\[
 \lambda_\eta=\lambda\sum_i\eta_i r_i^2.
\]
Consequently mass stationarity of
$\Phi=s\mu-(1-s)\nu$, where $\nu=-1$ at the base point, gives the ellipse equation
\[
 skf_i^2+(1-s)g_i^2=\text{constant}
 \quad\text{on the active types}.
\]
The value of the constant is immaterial; only its equality across active
types will be used.

\paragraph{Cancellation of the external block.}
Choose three types which are completely joined to every remaining type.
Let $B$ be their internal binary matrix and let $D$ be the diagonal
matrix of their three masses. Write $\operatorname{adj}(M)$ for the
classical adjugate of a square matrix $M$.  For a spectral variable $L$, define
\[
 T(L)=\det(LI-BD),\qquad
 N(L)=\boldsymbol1^TD\,\operatorname{adj}(LI-BD)\boldsymbol1.
\]
Equivalently, $N/T$ is the all-ones resolvent of the symmetric local
quotient, with vector $D^{1/2}\boldsymbol1$.  Define $P_0,N_0$ in the same
way for the external block.  For an empty external block take
$P_0=1,N_0=0$.  The full characteristic polynomial is
\[
 p(L)=T(L)P_0(L)-N(L)N_0(L).
\]
Indeed, the off-diagonal blocks of the symmetric quotient have rank one,
and the determinant formula for that rank-one join gives this identity
away from the local eigenvalues.  It is then a polynomial identity.

Suppose that the local Perron values satisfy $f_1>f_2>f_3>0$, and put
\[
 R_f=f_1/f_2,\qquad H=f_3/f_2,\qquad
 \rho=\frac{R_f^2-H^2}{1-H^2}>1.
\]
Consider the local mass directions, extended by zero on all external types,
\[
 h=(1,-\rho,\rho-1),\qquad j=(0,1,-1).
\]
Both preserve total mass.  Calculate $\rho$ at the stationary point and
hold it fixed when differentiating: we never differentiate $\rho$.
The definition gives $\sum h_if_i^2=0$.  The ellipse equation and
$\sum h_i=0$ then give $\sum h_ig_i^2=0$.  Hence
$\mu_h=\nu_h=0$.

All derivatives in the next formulas are derivatives in the three local
masses, with the external block fixed.  Set
\[
 a=NT_j-TN_j,\qquad
 q=\tfrac12(NT_{hh}-TN_{hh}),\qquad
 \mathcal C=q(-1)a(k)-a(-1)q(k).
\]
Direct differentiation of the join identity gives the exact identities
\[
 Np_j-P_0a=N_jp,\qquad
 \tfrac12Np_{hh}-P_0q=\tfrac12N_{hh}p.
\]
Thus, whenever $N(k)$ and $N(-1)$ are nonzero, at the two selected roots
\[
 p_j(L)=c(L)a(L),\qquad
 \tfrac12p_{hh}(L)=c(L)q(L),\qquad c(L)=P_0(L)/N(L).
\]
We check the nonzero denominators separately for each local pattern below.

Since $\mu_h=\nu_h=0$, implicit differentiation of the two simple roots
gives
\[
 \Phi_{hh}
 =-\frac{s p_{hh}(k)}{p_L(k)}
   +\frac{(1-s)p_{hh}(-1)}{p_L(-1)}.
\]
Stationarity in direction $j$ gives
$sp_j(k)/p_L(k)=(1-s)p_j(-1)/p_L(-1)$.  Eliminate the ratio $s/(1-s)$ using this equation
and then use the root reductions.  With
$\nu_j=-p_j(-1)/p_L(-1)$, the result is
\[
 \boxed{\displaystyle
 \Phi_{hh}=-\frac{2(1-s)\nu_j\,\mathcal C}{a(k)a(-1)}.}
\]
In both applications $\mu_j>0$, $\nu_j>0$ and $a(k),a(-1)<0$.
These facts also show that $p_j(k)$ and all factors cancelled in this
calculation are nonzero.  More explicitly, simplicity and the nonzero
first derivatives give
\[
 p_j(k)=-p_L(k)\mu_j\ne0,\qquad
 p_j(-1)=-p_L(-1)\nu_j\ne0.
\]
Since $p_j=ca$ at the selected roots and both $a$ values are nonzero,
we also have $c(k),c(-1)\ne0$.  It therefore remains to prove
$\mathcal C<0$.  The external block no longer appears in this sign test.

\paragraph{The pattern $S_3$.}
Let
\[
 S_3=\begin{pmatrix}1&1&0\\1&0&0\\0&0&0\end{pmatrix},
 \qquad\text{with masses }(x,y,z).
\]
The two independent types have least eigenfunction values of the same
nonzero sign, because their mutual block is absent.  The missing block
between types 1 and 3 forces type 1 to have that same sign.  Reverse $g$
so that all three local values are positive.

The identical external rows and the two internal row differences give
\[
 R_f=\frac{f_1}{f_2}=1+\frac yk,\qquad
 G=\frac{g_1}{g_2}=1-y,\qquad
 H=\frac{f_3}{f_2}=1-\frac{xF}{k},\qquad
 J=\frac{g_3}{g_2}=1+xG.
\]
Thus $0<y<1$, $R_f>1$, $0<H<1$ and $J>1$.  In particular
$\mu_j=k(f_2^2-f_3^2)>0$ and
$\nu_j=-(g_2^2-g_3^2)>0$.

Eliminating the two positive coefficients in the local ellipse equations
gives
\[
 (1-G^2)(1-H^2)-(J^2-1)(R_f^2-1)=0.
\]
After substitution, its left side is exactly
\[
 -\frac{xy(k+1)}{k^4}\{xD_S-2k^2y\},\qquad
 D_S=2k^2(1-y)^2+ky(2-y)^2+y^2(2-y)>0.
\]
Since $x,y>0$, it follows that
\[
 x=\frac{2k^2y}{D_S}.
\]
For this pattern the local polynomials and the first directional expression
are
\begin{align*}
 T(L)&=L(L^2-xL-xy),\\
 N(L)&=L^2(x+y+z)+Lx(y-z)-xyz,\\
 a(L)&=Lx(L+y)(-2L^2+Lx+xy).
\end{align*}
The two required resolvent numerators are nonzero.  At $L=-1$,
\[
 N(-1)=x(1-y)+y+z[1+x(1-y)]>0.
\]
At $L=k$,
\[
 N(k)=k^2(x+y)+kxy+z(k^2-kx-xy)>0.
\]
Here $k^2-kx-xy>0$, since the Perron eigenvalue of the proper two-type
principal block is strictly below the full Perron eigenvalue $k$.
The same inequality shows that $a(k)<0$, and $0<y<1$ shows
$a(-1)<0$.

The exact factorization in Appendix~\ref{app:local-S}, after
$k=1+K$ and $y=\zeta/(1+\zeta)$, expresses $\mathcal C$ as the negative
of a positive factor times a polynomial with nonnegative coefficients
and a positive constant coefficient. Every denominator is positive for $K,\zeta>0$. Hence
$\mathcal C<0$ and the cancellation formula gives $\Phi_{hh}>0$.

\paragraph{The pattern $Q_3$.}
Let
\[
 Q_3=\begin{pmatrix}1&1&1\\1&1&0\\1&0&0\end{pmatrix},
 \qquad\text{with masses }(x,y,w).
\]
The third type is independent, so strict threshold compatibility gives
$g_w\ne0$.  The row differences, including the common external rows,
give
\begin{align*}
 f_w&=(1-u)f_y,&g_w&=(1+ku)g_y,&u&=y/k\in(0,1),\\
 f_x&=[1+v(1-u)]f_y,&g_x&=[1-kv(1+ku)]g_y,&v&=w/k>0.
\end{align*}
Thus for the common cancellation formula we use
\[
 H=1-u,\quad J=1+ku,\quad R_f=1+vH,\quad G=1-kvJ.
\]
Again $R_f>1$, $0<H<1$, $|g_w|>|g_y|>0$, and hence
$\mu_j>0$, $\nu_j>0$.

The ellipse equation on types $y,w$ gives the ratio of its two positive
local coefficients.  Using that ratio in the equation for types $x,y$
gives
\[
 \frac{k(2+ku)}{2-u}(R_f^2-1)+(G^2-1)=0.
\]
Its left side factors as
\[
 \frac{kv}{2-u}\{D_Qv-2u(k+1)\},\qquad
 D_Q=(2+ku)(1-u)^2+k(2-u)(1+ku)^2>0.
\]
Consequently
\[
 v=\frac{2u(k+1)}{D_Q}.
\]
The local polynomials are
\begin{align*}
 T(L)&=L^3-(x+y)L^2-xwL+xyw,\\
 N(L)&=L^2(x+y+w)+Lw(x-y)-xyw,\\
 a(L)&=L^3y(y-2L).
\end{align*}
In particular
$a(k)=k^3y(y-2k)<0$ and $a(-1)=-y(y+2)<0$.
The numerator at the positive selected root is
\[
 N(k)=k^2(x+y)+w(k-y)(k+x)>0.
\]
To check $N(-1)\ne0$, let $Q_w=D^{1/2}Q_3D^{1/2}$ be the local
symmetric quotient.  Interlacing gives
$-1\le\lambda_{\min}(Q_w)$.  If the inequality is strict, then
\[
 \frac{N(-1)}{T(-1)}
 =(D^{1/2}\boldsymbol1)^T(-I-Q_w)^{-1}
   (D^{1/2}\boldsymbol1)<0,
\]
so $N(-1)\ne0$.  If equality holds, then $T(-1)=0$.
But $T,N$ cannot both vanish at $-1$: their sum there is
$w(1+y)-1$, and substituting $w(1+y)=1$ into $T(-1)$ gives
$-1-y\ne0$.  This proves that every root reduction and division used in
the cancellation formula is valid, even for an arbitrary external block.

Appendix~\ref{app:local-Q} gives the analogous exact factorization,
using $k=1+K$ and $u=\zeta/(1+\zeta)$. Its numerator polynomial has
nonnegative coefficients and a positive constant coefficient; its
denominator is positive. Consequently $\mathcal C<0$ and again
$\Phi_{hh}>0$.

\paragraph{Application to the five supports.}
The labels of a principal face are kept from its parent matrix.
In each row below the ordered triple induces the stated local pattern,
and every entry from that triple to the external types is one:
\[
\begin{array}{c|c|c|c}
 \text{support}&\text{local pattern}&\text{ordered local types}
    &\text{external types}\\ \hline
 G_1&S_3&(1,3,4)&(2,5)\\
 G_1[1234]&S_3&(1,3,4)&(2)\\
 G_1[1345]&S_3&(1,3,4)&(5)\\
 G_1[1235]&Q_3&(1,2,5)&(3)\\
 G_2&Q_3&(2,1,4)&(3,5)
\end{array}
\]
Thus each support in the statement has a direction with $\Phi_{hh}>0$.
Among the four-part supports, only $G_1[1245]$ remains.

\end{proof}

\subsection{The remaining four-part pattern}

It remains to treat $C=G_1[1245]$, namely
\[
C=\begin{pmatrix}
1&1&0&1\\
1&1&1&0\\
0&1&0&1\\
1&0&1&0
\end{pmatrix}.
\]
The sides $\{1,3\}$ and $\{2,4\}$ are completely joined; on each side
there is one clique part and one independent part.

\begin{proposition}\label{s9completion:update:C-boundary}
At a fixed ratio $k=\mu/\tau$, the total unnormalized mass
of a positive-mass $C$-graphon has no interior local minimum.
Consequently no strictly increasing function of $(\mu,\tau)$ has
a local maximum with all four masses positive.
\end{proposition}

\begin{proof}
\leavevmode\par
\paragraph{Fixed-ratio coordinates.}
Suppose all four masses are positive.  The matrix $C$ has inertia
$(3,1,0)$.  Indeed, in orthonormal reflection-even and reflection-odd
coordinates its two blocks are
\[
\begin{pmatrix}2&1\\1&1\end{pmatrix},\qquad
\begin{pmatrix}0&-1\\-1&-1\end{pmatrix}.
\]
The first block is positive definite and the second has one eigenvalue
of each sign.  Positive diagonal congruence preserves this inertia.
Thus $Q_C(w)$ has exactly one negative eigenvalue.  Write its extreme
eigenvalues as $\mu,-\tau$.  They are simple: the negative eigenvalue is
unique, and the Perron eigenvalue is simple because the support is
connected.  Moreover, $\mu>\tau>0$, since a positive-mass clique part
makes the nonnegative irreducible quotient matrix aperiodic.

Divide all masses by $\tau$.  Write the resulting, unnormalized masses
as $(a,b,c,d)$; the selected eigenvalues are now $k,-1$, where
$k=\mu/\tau>1$.  If these masses have total mass $\mathcal N$,
normalizing them divides every eigenvalue by $\mathcal N$.  The normalized pair is $(k/\mathcal N,1/\mathcal N)$.
At fixed $k$, decreasing $\mathcal N$ strictly increases both coordinates.
An interior maximum of any increasing objective would therefore give
a local minimum of total mass under this constraint.

The two clique parts together induce a clique of mass $a+b$.  Its Perron
eigenvalue is $a+b$.  Adding the other two positive-mass parts strictly
increases the Perron eigenvalue, so
\begin{equation}\label{s9completion:update:C-Perron}
0<a,b< a+b<k.
\end{equation}

\paragraph{The mass function.}
For $\lambda\ne0,a,b$, elimination of the coordinates on the two sides
gives the secular equation
\begin{equation}\label{s9completion:update:C-secular}
\left(\frac a{\lambda-a}+\frac c\lambda\right)
\left(\frac b{\lambda-b}+\frac d\lambda\right)=1.
\end{equation}
For example, writing $F_-=bf_2+df_4$, the eigenfunction equations give
$\lambda f_1=af_1+F_-$ and $\lambda f_3=F_-$.  Hence
$f_1=\lambda f_3/(\lambda-a)$, and the contribution of the first side is
$af_1+cf_3=\lambda\{a/(\lambda-a)+c/\lambda\}f_3$.
The second side gives the other factor in \eqref{s9completion:update:C-secular}.

Put
\[
u=\frac a{k-a}+\frac ck,\qquad
v=\frac a{1+a}+c.
\]
Both numbers are positive.  Applying \eqref{s9completion:update:C-secular} at $k$ and
$-1$ shows that the corresponding quantities on the other side are
$u^{-1}$ and $v^{-1}$:
\[
\frac b{k-b}+\frac dk=u^{-1},\qquad
\frac b{1+b}+d=v^{-1}.
\]
Define
\begin{equation}\label{s9completion:update:C-Hphi}
\mathcal H(x)=\frac{(k+1)x^2}{(k-x)(1+x)},\qquad
\phi(\mathcal H(x))=\frac{x^2}{1+x},\qquad 0<x<k.
\end{equation}
The derivative
\[
\mathcal H'(x)=\frac{(k+1)x\{2k+(k-1)x\}}{(k-x)^2(1+x)^2}
\]
is positive.  The function $\mathcal H$ maps $(0,k)$ onto $(0,\infty)$, so this
defines $\phi$ on all positive arguments.  Subtracting the two side
equations gives
\[
\mathcal H(a)=ku-v,\qquad \mathcal H(b)=k/u-v^{-1}.
\]
Since $a+c=v+a^2/(1+a)$, the total mass is
\begin{equation}\label{s9completion:update:C-total-mass}
\mathcal N_C(u,v)=v+v^{-1}
+\phi(ku-v)+\phi(k/u-v^{-1}).
\end{equation}
These are genuine local coordinates, including the constraints on the
eigenvalues.  Given nearby $u,v$, recover the masses by
\begin{equation}\label{s9completion:update:C-inverse}
\begin{aligned}
a&=\mathcal H^{-1}(ku-v),&c&=v-\frac a{1+a},\\
b&=\mathcal H^{-1}(k/u-v^{-1}),&d&=v^{-1}-\frac b{1+b}.
\end{aligned}
\end{equation}
At a positive-mass configuration, both arguments of $\mathcal H^{-1}$ and both
recovered independent masses are positive.  These strict inequalities
remain true under small changes of $u,v$.
The two secular products remain exactly one.  At $k$, an eigenfunction
can be chosen with coordinates
\[
f_3=1,\quad f_4=u,\quad
f_1=\frac{k}{k-a},\quad f_2=\frac{ku}{k-b},
\]
all positive.  Thus $k$ is the Perron eigenvalue.  Inertia makes the
reconstructed eigenvalue $-1$ the unique negative eigenvalue.  Thus the reconstructed eigenvalues $k,-1$ are the extreme eigenvalues.

\paragraph{Stationarity.}
For $0<x<k$, put
\[
D_x=2k+(k-1)x,\qquad E_x=3k+(k-1)x,
\]
and
\begin{equation}\label{s9completion:update:C-pJ}
\begin{split}
p(x)&=\phi'(\mathcal H(x))
=\frac{(x+2)(k-x)^2}{(k+1)D_x},\\
q(x)&=1-p(x)
=\frac{(x+1)^2(2k-x)}{(k+1)D_x},\\
J(x)&=-\frac1{\phi''(\mathcal H(x))}
=\frac{x(k+1)^2D_x^3}{2(x+1)^3(k-x)^3E_x}.
\end{split}
\end{equation}
To check the sign of the second derivative, differentiate $p$:
\[
p'(x)=-\frac{2(x+1)(k-x)E_x}{(k+1)D_x^2}<0.
\]
Consequently $\phi$ is strictly concave.  Also $p$ decreases from
$k/(k+1)$ to zero, so its range is exactly $(0,k/(k+1))$.

At a stationary point of \eqref{s9completion:update:C-total-mass}, differentiation
with respect to $u,v$ gives
\begin{equation}\label{s9completion:update:C-stationarity}
u^2=\frac{p(b)}{p(a)},\qquad
v^2=\frac{q(b)}{q(a)}.
\end{equation}
If $a=b$, these equations force $u=v=1$, and
\eqref{s9completion:update:C-inverse} then gives $c=d$.  Thus the balanced and
asymmetric cases below cover every possible interior local minimum.

\paragraph{The balanced case.}
Suppose $a=b$ at a stationary point.  Then
\[
c=d=\frac1{1+a},\qquad \mathcal H(a)=k-1.
\]
Equivalently,
\begin{equation}\label{s9completion:update:C-balance-relation}
2ka^2-(k-1)^2a-k(k-1)=0.
\end{equation}
The equation $1=a/(k-a)+c/k$, with $c>0$, also gives $a<k/2$.

Set $u=e^\varepsilon$ and keep $v=1$.  For $|\varepsilon|<\log k$, all four masses in the
following explicit inverse construction are positive:
\[
a_\varepsilon=\mathcal H^{-1}(ke^\varepsilon-1),\quad b_\varepsilon=\mathcal H^{-1}(ke^{-\varepsilon}-1),\quad
c_\varepsilon=\frac1{1+a_\varepsilon},\quad d_\varepsilon=\frac1{1+b_\varepsilon}.
\]
The selected eigenvalues remain $k,-1$.  The total mass on this curve is
\[
\mathcal N_C(e^\varepsilon,1)
=2+\phi(ke^\varepsilon-1)+\phi(ke^{-\varepsilon}-1).
\]
Its first derivative is zero at $\varepsilon=0$, while
\[
\left.\frac{d^2}{d\varepsilon^2}\mathcal N_C(e^\varepsilon,1)\right|_{\varepsilon=0}
=2k\left(p(a)-\frac{k}{J(a)}\right).
\]
The relation \eqref{s9completion:update:C-balance-relation} simplifies the numerator
to the following explicit identity:
\begin{equation}\label{s9completion:update:C-balanced-sign}
k-p(a)J(a)
=\frac{(k+1)^2\{a(2k^2-5k+1)+4k^2-k\}}
{4k(a+1)^3(k-a)E_a}.
\end{equation}
This can be checked by substituting \eqref{s9completion:update:C-pJ}, clearing
denominators, and reducing by
$2ka^2-(k-1)^2a-k(k-1)=0$.
Its sign is positive.  If $2k^2-5k+1\ge0$, the numerator in braces is
positive directly.  Otherwise $a<k/2$ gives
\[
a(2k^2-5k+1)+4k^2-k
>\frac{k}{2}(2k^2+3k-1)>0.
\]
Thus the second derivative of total mass is strictly negative.  Nearby
nonzero $\varepsilon$ decreases total mass.  After normalization, both selected
eigenvalue magnitudes increase.  A balanced point cannot be a local
maximum of any strictly increasing objective.

\paragraph{The asymmetric case.}
For $p$ in the range $(0,k/(k+1))$, define
\[
\psi(p(x))=\phi(\mathcal H(x))-p(x)\mathcal H(x)
=\frac{x^3}{D_x}.
\]
Then $\psi'(p(x))=-\mathcal H(x)$ and $\psi''(p(x))=J(x)$.
Since $\phi$ is concave, its tangent line is an upper bound:
\[
\phi(\Delta)\le p\Delta+\psi(p)\qquad(\Delta>0).
\]
Using two independently chosen slopes $p_1,p_2$ in
\eqref{s9completion:update:C-total-mass} gives
\begin{align*}
\mathcal N_C(u,v)\le{}&
(1-p_1)v+(1-p_2)v^{-1}+kp_1u+kp_2u^{-1}\\
&+\psi(p_1)+\psi(p_2).
\end{align*}
At
\[
u(p_1,p_2)=\sqrt{p_2/p_1},\qquad
v(p_1,p_2)=\sqrt{(1-p_2)/(1-p_1)},
\]
the right side becomes
\begin{equation}\label{s9completion:update:C-dual}
\mathcal M(p_1,p_2)=\psi(p_1)+\psi(p_2)
+2k\sqrt{p_1p_2}+2\sqrt{(1-p_1)(1-p_2)}.
\end{equation}
In particular,
\begin{equation}\label{s9completion:update:C-upper-bound-direction}
\mathcal N_C(u(p_1,p_2),v(p_1,p_2))\le\mathcal M(p_1,p_2).
\end{equation}
At a stationary point of $\mathcal N_C$, take
$p_1=p(a)$ and $p_2=p(b)$.  Equations
\eqref{s9completion:update:C-stationarity} show that these formulas recover the
original $u,v$.  Both tangent bounds are equalities there.  Moreover,
\[
\partial_1\mathcal M=-\mathcal H(a)+ku-v=0,\qquad
\partial_2\mathcal M=-\mathcal H(b)+k/u-v^{-1}=0.
\]
We may therefore change the two slopes.  If the resulting upper bound
decreases, the total mass of the reconstructed graphon decreases as
well.  Small changes preserve the positive-mass domain described after
\eqref{s9completion:update:C-inverse}.
Equivalently, a local minimum of $\mathcal N_C$ would imply a local
minimum of $\mathcal M$: near the equality point,
\[
\mathcal M(p_1,p_2)\ge
\mathcal N_C(u(p_1,p_2),v(p_1,p_2))\ge
\mathcal N_C(u,v)=\mathcal M(p(a),p(b)).
\]

\paragraph{The Hessian.}
Assume $a\ne b$, and abbreviate $p_a=p(a)$, $p_b=p(b)$,
$q_a=1-p_a$, $q_b=1-p_b$.  First differentiate
\eqref{s9completion:update:C-dual} with $p_1,p_2$ as independent variables.  At the
stationary point, write
\[
X=\frac{k}{\sqrt{p_ap_b}},\qquad
Y=\frac1{\sqrt{q_aq_b}}.
\]
The resulting Hessian is
\begin{equation}\label{s9completion:update:C-Hessian}
\nabla^2\mathcal M=
\begin{pmatrix}
J(a)-\frac12(Xp_b/p_a+Yq_b/q_a)&(X+Y)/2\\
(X+Y)/2&J(b)-\frac12(Xp_a/p_b+Yq_a/q_b)
\end{pmatrix}.
\end{equation}
We now express these stationary values $X,Y$ rationally.  Set
\[
R=\frac{\mathcal H(a)-\mathcal H(b)}{p_b-p_a}.
\]
The identities $\mathcal H(a)=ku-v$ and $\mathcal H(b)=k/u-v^{-1}$, together with
\eqref{s9completion:update:C-stationarity}, give
\[
R=X+Y,\qquad
\mathcal H(a)+\mathcal H(b)=(p_a+p_b)X-(2-p_a-p_b)Y.
\]
Thus
\begin{equation}\label{s9completion:update:C-XY-rational}
X=\frac{\mathcal H(a)+\mathcal H(b)+(2-p_a-p_b)R}{2},\qquad
Y=\frac{(p_a+p_b)R-\mathcal H(a)-\mathcal H(b)}2.
\end{equation}
This substitution is made after differentiating the function of the two
independent slopes.  It evaluates its Hessian at a stationary point.

Here is the exact determinant identity.  Put $U=a+b$, $V=ab$, and
\begin{align*}
E={}&-(k-1)UV-2kU^2+(2k^2-2k+2)V\\
&+4k(k-1)U+6k^2,
\end{align*}
and set
\begin{align*}
\mathcal D={}&4(2k-a)(2k-b)(k-a)^2(k-b)^2
(1+a)^2(1+b)^2\\
&\times(2+a)(2+b)E_aE_bE.
\end{align*}
Substitution of \eqref{s9completion:update:C-pJ} and
\eqref{s9completion:update:C-XY-rational} into \eqref{s9completion:update:C-Hessian} gives
\begin{equation}\label{s9completion:update:C-det-identity}
\det\nabla^2\mathcal M
=\frac{(k+1)^4(a-b)^2\Pi(k,U,V)}{\mathcal D}.
\end{equation}
Write $\Pi(k,U,V)=\sum_{i=0}^8 k^i\Pi_i(U,V)$, with coefficients listed in Appendix~\ref{s9completion:update:coefficients}.  The sign of $\Pi$ follows from the identity
\begin{equation}\label{s9completion:update:C-coeff-certificate}
-\Pi(a+b+z,a+b,ab)
=\sum_{r=0}^{8}z^r\sum_{j,m\ge0}c_{rjm}(ab)^j e_m(a,b),
\end{equation}
where $e_0=1$ and $e_m=a^m+b^m$ for $m\ge1$.
The coefficient matrices in Appendix~\ref{s9completion:update:coefficients}
list all $c_{rjm}$. Every entry is nonnegative, and some are positive.

Every denominator factor in \eqref{s9completion:update:C-det-identity} is positive.
For $E$, this also follows from the divided-difference identity
\[
E=(k+1)D_aD_b\frac{p(b)-p(a)}{a-b}>0,
\]
because $p$ is strictly decreasing.  Finally,
\eqref{s9completion:update:C-Perron} gives $z=k-a-b>0$.
The positive-coefficient identity
\eqref{s9completion:update:C-coeff-certificate} then proves $\Pi(k,U,V)<0$.
Since $a\ne b$, \eqref{s9completion:update:C-det-identity} is strictly negative.

The real symmetric Hessian therefore has a negative eigenvalue.
Because the gradient of $\mathcal M$ is zero, a sufficiently small
change in that direction decreases $\mathcal M$.  The upper bound
\eqref{s9completion:update:C-upper-bound-direction} is an equality at the starting
point, so the same change gives a strictly smaller total mass
$\mathcal N_C$.  This contradicts a local minimum.  The balanced case was already excluded. Hence no positive-mass
point is a local minimum of the fixed-ratio total mass, proving the claim.
\end{proof}

\subsection{Completion of the smooth reduction}
\begin{proof}[Proof of Proposition~\ref{s9completion:update:three-part-reduction}]
Take the connected, twin-reduced maximizing representative in
Proposition~\ref{thm:five-spread}. Its selected eigenvalues are simple,
its scores strict, and its active support is contained in $G_1$ or $G_2$.
Freeze $a=F_\mu$, $b=F_\tau$, $s=a/(a+b)$. Mass stationarity of $F$
implies mass stationarity of $\Phi_s=s\mu+(1-s)\tau$.
For all five masses positive, or on any of the four-part supports
$G_1[1234],G_1[1345],G_1[1235]$, Proposition~\ref{s9completion:update:join-exclusion}
supplies a direction with $\mu_h=\tau_h=0$ and
\[
 F_{hh}=a\mu_{hh}+b\tau_{hh}
 +(\mu_h,\tau_h)\nabla^2F(\mu_h,\tau_h)^T
 =(a+b)(\Phi_s)_{hh}>0,
\]
contradicting maximality. The only other four-part support is
$G_1[1245]=C$, excluded by
Proposition~\ref{s9completion:update:C-boundary} because both
coordinates can be increased. Thus at most three parts remain.
Rows $0$--$6$ of Table~\ref{tab:spread-supports} list exactly their
possible patterns, namely $H,P,Q$ and the stated degenerations.
\end{proof}

\section{Finite support enumeration}\label{app:supports}
An \emph{active support} is the principal submatrix on the types of
positive mass. A pattern is \emph{twin-reduced} when no two complete
rows agree, including diagonal entries. Such rows can be merged
without changing the represented graphon. Connectedness refers to
the undirected graph on the active types using off-diagonal ones;
a one-type pattern is connected by convention.

For each of the six $H_S$ in \eqref{eq:six-templates}, inspect its
$2^7-1$ nonempty principal supports, merge identical rows, discard
disconnected patterns, and identify matrices under simultaneous
row and column permutations. This gives the 22 representatives in
Table~\ref{tab:spread-supports}. The table records a containment
certificate in $G_1$ or an induced forbidden support in every case.
Thus the finite check used in Proposition~\ref{thm:five-spread} is
specified entirely by binary matrices and vertex subsets.

\begin{table}[!ht]
 \centering\footnotesize
 \renewcommand{\arraystretch}{1.05}
 \begin{tabular}{rccl}
 \hline
 ID&Order&Upper-triangular word&Certificate\\\hline
 0&1&\texttt{0}&$G_1:3$\\
1&1&\texttt{1}&$G_1:1$\\
2&2&\texttt{01|0}&$G_1:35$\\
3&2&\texttt{11|0}&$G_1:13$\\
4&3&\texttt{101|01|0}&$G_1:145$\\
5&3&\texttt{111|01|0}&$G_1:135$\\
6&3&\texttt{110|11|0}&$G_1:124$\\
7&4&\texttt{1101|001|01|0}&$G_1:1345$\\
8&4&\texttt{1110|111|00|0}&$G_1:1234$\\
9&4&\texttt{1101|110|01|0}&$G_1:1245$\\
10&4&\texttt{1101|111|01|0}&$G_1:1235$\\
11&5&\texttt{11001|1101|001|01|0}&$F_1:12345$\\
12&5&\texttt{11101|1110|001|01|0}&$G_1$\\
13&5&\texttt{11101|1111|001|01|0}&$F_2:12345$\\
14&5&\texttt{11100|1110|111|00|0}&$F_3:12345$\\
15&5&\texttt{11101|1111|110|01|0}&$G_2$\\
16&6&\texttt{111011|11110|0011|011|00|0}&$F_2:12345$\\
17&6&\texttt{111001|11101|1110|001|01|0}&$F_3:12345$\\
18&6&\texttt{111001|11101|1111|001|01|0}&$F_3:12345$\\
19&6&\texttt{111011|11111|1110|011|00|0}&$F_2:23456$\\
20&7&\texttt{1110011|111011|11110|0011|011|00|0}&$F_3:12345$\\
21&7&\texttt{1111011|111111|11110|0011|011|00|0}&$F_2:12456$\\
 \hline
 \end{tabular}
 \caption{Connected twin-reduced supports of the six seven-part
 templates. Encode the upper triangle, including the diagonal, row by
 row; bars separate rows. A certificate $G_1:S$ means that the pattern
 is isomorphic to the principal submatrix of $G_1$ on the indicated
 vertex set. A certificate $F_j:S$ means that the pattern contains an
 induced copy of $F_j$ on that vertex set. Vertex sets use one-based
 indices in the displayed representative.}
 \label{tab:spread-supports}
\end{table}

\clearpage
\section{Local mass-variation sign certificates}\label{app:local}
The notation $a(L),q(L),\rho,\mathcal C$ is that of
Proposition~\ref{s9completion:update:join-exclusion}.
The identities below are rational-function identities, obtained by
substitution and clearing denominators. Their coefficient signs give
uniform proofs, rather than numerical tests at selected stationary points.

\subsection{The $S_3$ certificate}\label{app:local-S}

In the definitions of $a,q,\rho,\mathcal C$, substitute the displayed value
of $x$, and then put
\[
 k=1+K,\qquad y=\frac{\zeta}{1+\zeta},\qquad K,\zeta>0.
\]
All dependence of $\mathcal C$ on $z$ cancels, and the identity is
\[
 \mathcal C=
 -\frac{\zeta^2(K+1)^4(K+2)\mathcal B_S(K,\zeta)}
 {(\zeta+1)(K+\zeta+1)(K\zeta+K+2\zeta+1)\mathcal A_S(K,\zeta)^2},
\]
where
\[
 \mathcal A_S(K,\zeta)=2K^2\zeta+2K^2+K\zeta^3+4K\zeta^2+8K\zeta+4K
                  +2\zeta^3+6\zeta^2+6\zeta+2.
\]
Write $\mathcal B_S(K,\zeta)=\sum_{i=0}^5K^i B_{S,i}(\zeta)$.
In the following table a list $[c_0,\ldots,c_d]$ means the polynomial
$\sum_{j=0}^dc_j\zeta^j$; the order is ascending powers of $\zeta$:
\begin{align*}
 B_{S,0}&:[12,96,328,624,720,512,216,48,4],\\
 B_{S,1}&:[60,432,1312,2184,2160,1280,432,72,4],\\
 B_{S,2}&:[120,768,2048,2952,2484,1216,318,36,1],\\
 B_{S,3}&:[120,672,1552,1920,1368,544,102,6],\\
 B_{S,4}&:[60,288,568,600,360,112,12],\\
 B_{S,5}&:[12,48,80,72,36,8].
\end{align*}
Both $\mathcal A_S$ and $\mathcal B_S$ have nonnegative coefficients
and positive constant terms.
The displayed identity therefore proves $\mathcal C<0$.  The cancellation formula gives
$\Phi_{hh}>0$, so this stationary point is not a local maximum.

\subsection{The $Q_3$ certificate}\label{app:local-Q}
For the second certificate, substitute $y=ku$, $w=kv$, the displayed
value of $v$, and the definition
$\rho=(R_f^2-H^2)/(1-H^2)$ into $\mathcal C$.  All dependence on $x$
cancels.  Put
\[
 k=1+K,\qquad u=\frac{\zeta}{1+\zeta},\qquad K,\zeta>0.
\]
The exact identity is
\[
 \mathcal C=
 -\frac{4\zeta^2(K+1)^5(K+2)(\zeta+1)^2\mathcal B_Q(K,\zeta)}
 {\mathcal Z_Q(K,\zeta)^4},
\]
where
\[
 \mathcal Z_Q(K,\zeta)=K^2\zeta^3+2K^2\zeta^2+3K\zeta^3+8K\zeta^2+4K\zeta
                  +2\zeta^3+6\zeta^2+6\zeta+2.
\]
Write $\mathcal B_Q(K,\zeta)=\sum_{i=0}^5K^iB_{Q,i}(\zeta)$.  With the same
ascending-list convention, its coefficient table is
\begin{align*}
 B_{Q,0}&:[12,96,328,624,720,512,216,48,4],\\
 B_{Q,1}&:[0,48,328,936,1440,1280,648,168,16],\\
 B_{Q,2}&:[0,0,80,456,1044,1216,750,228,25],\\
 B_{Q,3}&:[0,0,0,72,324,544,420,150,19],\\
 B_{Q,4}&:[0,0,0,0,36,112,114,48,7],\\
 B_{Q,5}&:[0,0,0,0,0,8,12,6,1].
\end{align*}
All nonzero coefficients of $\mathcal Z_Q$ and $\mathcal B_Q$ are
positive, and
$\mathcal B_Q(0,0)=12$.  Thus $\mathcal C<0$, and the cancellation
formula again gives $\Phi_{hh}>0$.  This excludes a local maximum.

\section{The four-part determinant certificate}\label{s9completion:update:coefficients}
The polynomial and coefficient matrices below verify the determinant
identity \eqref{s9completion:update:C-det-identity} and its strict
negative sign under $k>a+b>0$. They are separated from the argument
so that the fixed-ratio mass variation can be read without the expansions.
\begingroup\small
\subsection*{The determinant polynomial}
The exact symmetric polynomial in the determinant identity is
\[\Pi(k,U,V)=\sum_{i=0}^{8}k^i\Pi_i(U,V).\]
\begin{align*}
\Pi_{0}(U,V)&=- 5 U^{2} V^{4} - 8 U V^{4} - 4 V^{4}\\
&\quad{}- U^{3} V^{4}\\
\end{align*}
\begin{align*}
\Pi_{1}(U,V)&=36 U V^{4} + 36 U V^{3} + 16 V^{4}\\
&\quad{}+45 U^{3} V^{3} + 24 U^{2} V^{4} + 72 U^{2} V^{3}\\
&\quad{}+9 U^{4} V^{3} + 5 U^{3} V^{4}\\
\end{align*}
\begin{align*}
\Pi_{2}(U,V)&=- 260 U V^{3} - 36 V^{4} - 72 V^{3}\\
&\quad{}- 352 U^{2} V^{3} - 120 U^{2} V^{2} - 80 U V^{4}\\
&\quad{}- 192 U^{3} V^{3} - 240 U^{3} V^{2} - 51 U^{2} V^{4}\\
&\quad{}- 36 U^{4} V^{3} - 150 U^{4} V^{2} - 10 U^{3} V^{4}\\
&\quad{}- 30 U^{5} V^{2}\\
\end{align*}
\begin{align*}
\Pi_{3}(U,V)&=480 U V^{2} + 56 V^{4} + 188 V^{3}\\
&\quad{}+1244 U^{2} V^{2} + 116 U V^{4} + 656 U V^{3}\\
&\quad{}+176 U^{3} V + 64 U^{2} V^{4} + 766 U^{2} V^{3}\\
&\quad{}+10 U^{3} V^{4} + 351 U^{3} V^{3} + 1258 U^{3} V^{2}\\
&\quad{}+54 U^{4} V^{3} + 558 U^{4} V^{2} + 352 U^{4} V\\
&\quad{}+44 U^{6} V + 90 U^{5} V^{2} + 220 U^{5} V\\
\end{align*}
\begin{align*}
\Pi_{4}(U,V)&=- 120 U^{6} - 192 U^{5} - 96 U^{4}\\
&\quad{}- 24 U^{7} - 344 V^{3} - 480 V^{2}\\
&\quad{}- 1004 U V^{3} - 1860 U V^{2} - 64 V^{4}\\
&\quad{}- 3134 U^{2} V^{2} - 1056 U^{2} V - 116 U V^{4}\\
&\quad{}- 2368 U^{3} V - 51 U^{2} V^{4} - 972 U^{2} V^{3}\\
&\quad{}- 5 U^{3} V^{4} - 351 U^{3} V^{3} - 2430 U^{3} V^{2}\\
&\quad{}- 36 U^{4} V^{3} - 816 U^{4} V^{2} - 1960 U^{4} V\\
&\quad{}- 88 U^{6} V - 90 U^{5} V^{2} - 696 U^{5} V\\
\end{align*}
\begin{align*}
\Pi_{5}(U,V)&=1128 U^{5} + 1584 U^{4} + 768 U^{3}\\
&\quad{}+24 U^{7} + 312 U^{6} + 784 V^{2}\\
&\quad{}+2112 U V + 56 V^{4} + 384 V^{3}\\
&\quad{}+80 U V^{4} + 1004 U V^{3} + 3132 U V^{2}\\
&\quad{}+766 U^{2} V^{3} + 4236 U^{2} V^{2} + 5344 U^{2} V\\
&\quad{}+2430 U^{3} V^{2} + 5720 U^{3} V + 24 U^{2} V^{4}\\
&\quad{}+3000 U^{4} V + U^{3} V^{4} + 192 U^{3} V^{3}\\
&\quad{}+696 U^{5} V + 9 U^{4} V^{3} + 558 U^{4} V^{2}\\
&\quad{}+44 U^{6} V + 30 U^{5} V^{2}\\
\end{align*}
\begin{align*}
\Pi_{6}(U,V)&=- 3576 U^{4} - 4752 U^{3} - 2304 U^{2}\\
&\quad{}- 120 U^{6} - 1128 U^{5} - 1408 V\\
&\quad{}- 36 V^{4} - 344 V^{3} - 1208 V^{2}\\
&\quad{}- 656 U V^{3} - 3132 U V^{2} - 4656 U V\\
&\quad{}- 3134 U^{2} V^{2} - 7376 U^{2} V - 36 U V^{4}\\
&\quad{}- 5720 U^{3} V - 5 U^{2} V^{4} - 352 U^{2} V^{3}\\
&\quad{}- 1960 U^{4} V - 45 U^{3} V^{3} - 1258 U^{3} V^{2}\\
&\quad{}- 220 U^{5} V - 150 U^{4} V^{2}\\
\end{align*}
\begin{align*}
\Pi_{7}(U,V)&=4752 U^{3} + 6240 U^{2} + 3072 U\\
&\quad{}+192 U^{5} + 1584 U^{4} + 1152 V\\
&\quad{}+16 V^{4} + 188 V^{3} + 784 V^{2}\\
&\quad{}+260 U V^{3} + 1860 U V^{2} + 4656 U V\\
&\quad{}+1244 U^{2} V^{2} + 5344 U^{2} V + 8 U V^{4}\\
&\quad{}+240 U^{3} V^{2} + 2368 U^{3} V + 72 U^{2} V^{3}\\
&\quad{}+352 U^{4} V\\
\end{align*}
\begin{align*}
\Pi_{8}(U,V)&=- 2304 U^{2} - 3072 U - 1536\\
&\quad{}- 96 U^{4} - 768 U^{3} - 1408 V\\
&\quad{}- 4 V^{4} - 72 V^{3} - 480 V^{2}\\
&\quad{}- 36 U V^{3} - 480 U V^{2} - 2112 U V\\
&\quad{}- 176 U^{3} V - 120 U^{2} V^{2} - 1056 U^{2} V\\
\end{align*}

\subsection*{The full positive-coefficient certificate}
Put $e_0(a,b)=1$ and $e_m(a,b)=a^m+b^m$ for $m\ge1$.
The following matrices give every coefficient in
\[ -\Pi(a+b+z,a+b,ab)=\sum_{r=0}^{8}z^r\sum_{j,m\ge0}c_{rjm}(ab)^j e_m(a,b). \]
In $C_r=(c_{rjm})$, rows start at $j=0$ and columns at $m=0$.
All omitted entries are zero. Every displayed entry is nonnegative, and each matrix has a positive entry.
Thus the displayed polynomial is strictly positive when $a,b,z>0$.
\[\fitcertificate{$C_0=\left(\begin{array}{rrrrrrrrrrrr}
0 & 0 & 0 & 0 & 0 & 0 & 0 & 0 & 96 & 192 & 120 & 24\\
0 & 0 & 0 & 0 & 0 & 0 & 944 & 1904 & 1348 & 404 & 40 & 0\\
0 & 0 & 0 & 0 & 3864 & 8216 & 6686 & 2594 & 450 & 26 & 0 & 0\\
0 & 0 & 8532 & 20184 & 19151 & 9135 & 2197 & 233 & 8 & 0 & 0 & 0\\
11036 & 31064 & 35003 & 20160 & 6176 & 935 & 61 & 1 & 0 & 0 & 0 & 0\\
42620 & 29591 & 11131 & 2193 & 206 & 7 & 0 & 0 & 0 & 0 & 0 & 0\\
13484 & 3301 & 403 & 21 & 0 & 0 & 0 & 0 & 0 & 0 & 0 & 0\\
500 & 35 & 0 & 0 & 0 & 0 & 0 & 0 & 0 & 0 & 0 & 0\\
\end{array}\right)$}\]
\[\fitcertificate{$C_1=\left(\begin{array}{rrrrrrrrrrrr}
0 & 0 & 0 & 0 & 0 & 0 & 0 & 1152 & 2256 & 1464 & 360 & 24\\
0 & 0 & 0 & 0 & 0 & 9648 & 19616 & 14684 & 5060 & 768 & 44 & 0\\
0 & 0 & 0 & 32832 & 72844 & 63910 & 28110 & 6324 & 690 & 30 & 0 & 0\\
0 & 58428 & 150812 & 157961 & 85633 & 25331 & 4012 & 322 & 9 & 0 & 0 & 0\\
190640 & 243981 & 161470 & 59844 & 12484 & 1434 & 76 & 1 & 0 & 0 & 0 & 0\\
198494 & 90497 & 23768 & 3562 & 276 & 7 & 0 & 0 & 0 & 0 & 0 & 0\\
29300 & 5500 & 564 & 21 & 0 & 0 & 0 & 0 & 0 & 0 & 0 & 0\\
710 & 35 & 0 & 0 & 0 & 0 & 0 & 0 & 0 & 0 & 0 & 0\\
\end{array}\right)$}\]
\[\fitcertificate{$C_2=\left(\begin{array}{rrrrrrrrrrr}
0 & 0 & 0 & 0 & 0 & 0 & 5952 & 11568 & 7800 & 2184 & 216\\
0 & 0 & 0 & 0 & 41520 & 86336 & 68588 & 26412 & 4968 & 396 & 0\\
0 & 0 & 114072 & 269556 & 257508 & 127008 & 33900 & 4710 & 270 & 0 & 0\\
157080 & 457660 & 537988 & 330870 & 114775 & 22454 & 2292 & 81 & 0 & 0 & 0\\
682572 & 522710 & 228175 & 58164 & 8368 & 561 & 9 & 0 & 0 & 0 & 0\\
285096 & 91628 & 17164 & 1671 & 54 & 0 & 0 & 0 & 0 & 0 & 0\\
21636 & 2775 & 135 & 0 & 0 & 0 & 0 & 0 & 0 & 0 & 0\\
180 & 0 & 0 & 0 & 0 & 0 & 0 & 0 & 0 & 0 & 0\\
\end{array}\right)$}\]
\[\fitcertificate{$C_3=\left(\begin{array}{rrrrrrrrrr}
0 & 0 & 0 & 0 & 0 & 17280 & 33600 & 23424 & 7104 & 816\\
0 & 0 & 0 & 97488 & 210080 & 177796 & 75204 & 16192 & 1496 & 0\\
0 & 207504 & 536276 & 565162 & 311146 & 94646 & 15248 & 1020 & 0 & 0\\
719404 & 971194 & 680822 & 271399 & 61798 & 7336 & 306 & 0 & 0 & 0\\
875496 & 447107 & 133736 & 22514 & 1776 & 34 & 0 & 0 & 0 & 0\\
171380 & 38002 & 4350 & 170 & 0 & 0 & 0 & 0 & 0 & 0\\
5760 & 340 & 0 & 0 & 0 & 0 & 0 & 0 & 0 & 0\\
\end{array}\right)$}\]
\[\fitcertificate{$C_4=\left(\begin{array}{rrrrrrrrr}
0 & 0 & 0 & 0 & 30816 & 60192 & 43080 & 13704 & 1680\\
0 & 0 & 134880 & 306128 & 278080 & 128224 & 30488 & 3080 & 0\\
208608 & 615364 & 730194 & 450054 & 153504 & 27790 & 2100 & 0 & 0\\
990732 & 804054 & 367616 & 95611 & 12896 & 630 & 0 & 0 & 0\\
485904 & 169279 & 32875 & 3015 & 70 & 0 & 0 & 0 & 0\\
44158 & 5895 & 280 & 0 & 0 & 0 & 0 & 0 & 0\\
420 & 0 & 0 & 0 & 0 & 0 & 0 & 0 & 0\\
\end{array}\right)$}\]
\[\fitcertificate{$C_5=\left(\begin{array}{rrrrrrrr}
0 & 0 & 0 & 34560 & 67920 & 49560 & 16200 & 2040\\
0 & 110016 & 270080 & 267408 & 134568 & 34752 & 3740 & 0\\
403536 & 558540 & 390564 & 149394 & 30186 & 2550 & 0 & 0\\
544008 & 289762 & 86306 & 13242 & 765 & 0 & 0 & 0\\
119664 & 27112 & 2916 & 85 & 0 & 0 & 0 & 0\\
4302 & 255 & 0 & 0 & 0 & 0 & 0 & 0\\
\end{array}\right)$}\]
\[\fitcertificate{$C_6=\left(\begin{array}{rrrrrrr}
0 & 0 & 23808 & 47088 & 34824 & 11544 & 1464\\
49024 & 137856 & 153504 & 85168 & 23736 & 2684 & 0\\
238568 & 195428 & 85322 & 19410 & 1830 & 0 & 0\\
126444 & 44150 & 7868 & 549 & 0 & 0 & 0\\
12112 & 1571 & 61 & 0 & 0 & 0 & 0\\
122 & 0 & 0 & 0 & 0 & 0 & 0\\
\end{array}\right)$}\]
\[\fitcertificate{$C_7=\left(\begin{array}{rrrrrr}
0 & 9216 & 18336 & 13680 & 4560 & 576\\
35520 & 47648 & 29792 & 8960 & 1056 & 0\\
49680 & 25980 & 6820 & 720 & 0 & 0\\
11340 & 2476 & 216 & 0 & 0 & 0\\
416 & 24 & 0 & 0 & 0 & 0\\
\end{array}\right)$}\]
\[\fitcertificate{$C_8=\left(\begin{array}{rrrrr}
1536 & 3072 & 2304 & 768 & 96\\
6016 & 4416 & 1440 & 176 & 0\\
3168 & 1008 & 120 & 0 & 0\\
312 & 36 & 0 & 0 & 0\\
4 & 0 & 0 & 0 & 0\\
\end{array}\right)$}\]

\endgroup

\section{A rational certificate for the path branch}\label{app:path-convexity}
For Lemma~\ref{lem:path-strict-convex}, let $N$ be
\eqref{eq:domain-N} and define the following polynomials by cancellation:
\begin{align*}
 A_0={}&(1-u)^2(k-u)^2(k-1)(1-ku)^2N_u,\\
 B_0={}&(1-u)^4(k-u)^4(k-1)^3(1-ku)^5
                      (N_{kk}N_{uu}-N_{ku}^2),\\
 C_0={}&(1-u)(k-u)^2(k-1)^2(1-ku)^2N_k,\\
 D_0={}&(1-u)(k-u)^2(k-1)^2(1-ku)^2(N-kN_k),\\
 E_0={}&(1-u)^2(k-u)^3(k-1)^2(1-ku)^3N_{ku}.
\end{align*}
Their bidegrees in $(k,u)$ are
\[
 (6,7),\quad(12,15),\quad(6,7),\quad(6,7),\quad(8,9),
\]
respectively.

On a rectangle $[a,b]\times[0,h]$, substitute
$k=a+(b-a)x$, $u=hy$. For the resulting polynomial
$R(x,y)=\sum_{i=0}^m\sum_{j=0}^n c_{ij}x^iy^j$, its tensor
Bernstein coefficients of bidegree $(m,n)$ are
\begin{equation}\label{eq:path-bernstein-coefficients}
 \beta_{pq}=\sum_{i=0}^p\sum_{j=0}^q
 c_{ij}\frac{\binom pi}{\binom mi}\frac{\binom qj}{\binom nj}.
\end{equation}
Indeed, these are the coefficients in the basis
$\binom mp x^p(1-x)^{m-p}\binom nq y^q(1-y)^{n-q}$,
whose nonnegative functions sum to one on the unit square.
Thus a lower bound on every coefficient is a lower bound on $R$.

In Table~\ref{tab:path-convexity}, an entry $j$ means that every
coefficient is at least $10^j$. The $A_0$ column uses the univariate
upper edge $A_0(k,h)$ of degree six; the other columns use the full
rectangle and the bidegrees above. The entries follow by rational
substitution into \eqref{eq:path-bernstein-coefficients}.

\begin{table}[!htb]
 \centering\small
 \renewcommand{\arraystretch}{1.08}
 \begin{tabular}{ccc|rrrrr}
 \toprule
 $a$&$b$&$h$&$A_0(k,h)$&$B_0$&$C_0$&$D_0$&$E_0$\\\midrule
 $5/2$&$21/8$&$93/1000$&$-2$&$1$&$0$&$0$&$1$\\
 $21/8$&$11/4$&$39/500$&$-1$&$1$&$0$&$1$&$1$\\
 $11/4$&$23/8$&$13/200$&$-1$&$2$&$1$&$1$&$1$\\
 $23/8$&$3$&$53/1000$&$-1$&$2$&$1$&$1$&$2$\\
 $3$&$25/8$&$43/1000$&$-1$&$2$&$1$&$1$&$2$\\
 $25/8$&$13/4$&$17/500$&$-1$&$2$&$1$&$1$&$2$\\
 $13/4$&$27/8$&$1/40$&$-1$&$3$&$1$&$1$&$2$\\
 $27/8$&$7/2$&$9/500$&$-1$&$3$&$1$&$1$&$2$\\
 $7/2$&$29/8$&$11/1000$&$-1$&$3$&$1$&$1$&$2$\\
 $29/8$&$15/4$&$1/200$&$-1$&$3$&$1$&$1$&$2$\\\bottomrule
 \end{tabular}
 \caption{Exact lower bounds for every Bernstein coefficient.}
 \label{tab:path-convexity}
\end{table}

All clearing factors are positive on these rectangles. For
$5/2\le k<k_*$, $N_u(k,0)<0$; the positive $A_0(k,h)$ bound
and $N_{uu}>0$ trap the unique root in $(0,h)$.
The other columns give $N_k>0$, $N-kN_k>0$, $N_{ku}>0$, and
$N_{kk}N_{uu}-N_{ku}^2>0$ there. Since $k_*<15/4$, the ten
rectangles cover the required branch, including its endpoint $u(k_*)=0$.
This proves every sign used in Lemma~\ref{lem:path-strict-convex}.
The definitions, coefficient formula, and finite table specify the
certificate independently of any computation file.

\section{Supporting proofs for the feasible region}\label{app:domain-details}
The first four subsections supply the family and radial calculations
used in Section~\ref{sec:domain}, independently of the weighted-spread
phase theorem. The last subsection records the remaining algebraic
and regularity details for Section~\ref{sec:comparison}.

\subsection{Elimination of the remaining families}\label{app:domain-families}
\begin{lemma}[Only balanced $H$ and $P$ remain]\label{lem:families}
Under the hypotheses of Proposition~\ref{s9completion:update:three-part-reduction}, a maximizing
representative can be taken to be a balanced $H$, a member of the
$P$-family, or a two-part degeneration.
\end{lemma}
\begin{proof}
For $H$ write the positive masses as $x,y,z$ and $v=yz$. The
characteristic polynomial is
\[
 \lambda^3-x\lambda^2-[x(1-x)+v]\lambda-xv.
\]
The quotient has inertia $(1,2,0)$. At an unbalanced point $y\ne z$,
write its roots as $\mu,-\tau,-\sigma$, where
$0<\sigma<\tau$ by Lemma~\ref{lem:spread-simple}. Put
$d=\mu-\tau$, $x=d-\sigma$, and $D=\mu\tau+d\sigma$.
Coefficient comparison gives
\[
 E_H(\mu,\tau,\sigma)
 =x\{D-x(1-x)\}-\mu\tau\sigma=0.
\]
If $(E_H)_\sigma\ne0$, the coordinates $(\mu,\tau)$ can be varied
freely nearby: solve for $\sigma$, put $v=D-x(1-x)$, and recover
$y,z$ as the roots of $r^2-(1-x)r+v=0$. Their positivity and
distinctness persist locally. Thus no increasing $F$ has a local
maximum there. On a realization,
$(E_H)_\sigma=2x\sigma+\sigma^2-2v$.
If this derivative vanishes, coefficient comparison gives
\[
 v=x\sigma+\sigma^2/2,\quad
 \mu\tau=x^2+x\sigma/2,\quad
 \sigma^2+x\sigma+4x^2-2x=0.
\]
In particular $x<1/2$. Direct differentiation at that point gives
\[
 (E_H)_\tau=(\tau-\sigma)(\tau+2x+\sigma)>0,
 \qquad (E_H)_{\sigma\sigma}=2(2x-\sigma-1)<0.
\]
Holding $\mu$ fixed and solving for $\tau(\sigma)$ therefore gives
$\tau'=0$ and $\tau''>0$. The masses remain positive and unbalanced,
contradicting maximality of $F$. Hence $y=z$, or a mass is zero.

For $Q$, with positive masses $x,y,z$, the polynomial is
$\lambda^3-(x+y)\lambda^2-yz\lambda+xyz$, with roots
$\mu,\theta,-\tau$ and $0<\theta\le x$. Put
$\xi=\mu+\theta-\tau$ and $D=\mu\tau-\theta(\mu-\tau)$.
On a realization $\xi=x+y$ and $D=yz>0$. The spectral constraint is
\[
 E_Q=D^2-\xi(1-\xi)D+\mu\theta\tau(1-\xi)=0.
\]
On a realization,
\[
 (E_Q)_\theta=z(x^2+2y\theta-\theta^2)>0.
\]
Thus $(\mu,\tau)$ can be varied freely; the reconstructed masses are
$x=\mu\theta\tau/D$, $y=\xi-x$, $z=1-\xi$. This excludes an interior
maximum for any strictly increasing $F$. Boundary faces give the
two-part patterns already listed.
\end{proof}

\subsection{Radial parametrizations and the path minimum}\label{app:domain-radial}
For a balanced $H$ with masses $(c,(1-c)/2,(1-c)/2)$,
\[
 \mu=\frac{1+c+\sqrt{1+10c-7c^2}}4,
 \qquad \tau=\frac{1-c}2.
\]
These values give \eqref{eq:Hconic} and the masses in
\eqref{eq:Hmasses}.

For $P$ with positive masses $x,y,z$, the characteristic polynomial is
\[
 p_P(\lambda)=\lambda^3-x\lambda^2-y(x+z)\lambda+xyz.
\]
Its roots are $\mu>\theta>0>-\tau$. Interlacing with the
principal block on types $1,3$ gives $0<\theta\le x$, and
$p_P(x)=-x^2y\ne0$ makes the last inequality strict. The trace
identity therefore gives $\mu-\tau=x-\theta>0$.
Put $k=\mu/\tau>1$ and $u=\theta/x\in(0,1)$.
Coefficient comparison after rescaling by $1/\tau$ gives the
unnormalized path masses in \eqref{eq:path-parameterization}.
Since $Y>0$ and $k-u>0$, the formula for $Y$ forces $u<1/k$.
Conversely, for $0<u<1/k$ the displayed masses are positive and
their eigenvalues are $k,uX,-1$. Their sum is $N$ in
\eqref{eq:domain-N}; normalization gives
$(\mu,\tau)=(k/N,1/N)$. The endpoint $u=0$ is the split face.

\begin{lemma}[Unique radial path minimum]\label{prop:path-convex}
For each $k>1$, $N$ is strictly convex in $u$ on $[0,1/k)$.
For $1<k<k_*$ its unique minimizer is $u(k)$ from $N_u(k,u)=0$.
For $k\ge k_*$ the unique minimizer is zero, and
\begin{equation}\label{eq:splitn}
 n_P(k)=n_S(k):=k+\frac1{k-1}.
\end{equation}
\end{lemma}
\begin{proof}
Both $X_{uu}$ and $Y_{uu}$ are positive. Also
\[
 Z=\frac{k}{k+1}\left(\frac1{1-ku}-\frac{k}{k-u}\right),
 \quad Z_{uu}=\frac{2k}{k+1}
 \left(\frac{k^2}{(1-ku)^3}-\frac{k}{(k-u)^3}\right)>0.
\]
Finally, $N_u(k,0)=(k^2-4k+1)/(k-1)$ and $N\to\infty$
as $u\uparrow1/k$. Strict convexity proves the claims, including
continuity of the minimizing branch at $k_*$.
\end{proof}

The split quotient has trace equal to its clique mass $c$ and
determinant $-c(1-c)$. Its two roots give \eqref{eq:Sconic} and
the normalized masses in \eqref{eq:Smasses}. At $k=k_*$ the clique
mass is $2/3$, yielding $(\mu_*,\tau_*)$.

\subsection{The unique radial junction}\label{app:domain-crossing}
The junction is determined by the polynomial
\begin{align}
 R(k)={}&12k^{14}+108k^{13}+384k^{12}+239k^{11}
 -2266k^{10}-6793k^9-6056k^8\notag\\
 &+3330k^7+8684k^6+3638k^5-1772k^4
 -3649k^3-414k^2+567k-108.\label{eq:domain-R}
\end{align}

\begin{proof}[Proof of Lemma~\ref{lem:cross}]
For an interior minimizer define the two polynomials
\[
 A=(u-1)(u-k)(k-1)(k+1)(ku-1)(N-n_H),
\]
\[
 D=(u-1)^2(u-k)^2(k-1)(ku-1)^2N_u.
\]
Their exact resultant is
\[
 \Res_u(A,D)=k^{13}(k-1)^{22}(k+1)R(k).
\]
All denominator-clearing factors are nonzero in the physical interior.
Moreover
\begin{align*}
 R(1+v)={}&12v^{14}+276v^{13}+2880v^{12}+17639v^{11}
 +68607v^{10}+169416v^9\\
 &+235384v^8+47924v^7-497448v^6-1062848v^5\\
 &-1134288v^4-706624v^3-253504v^2-48128v-4096.
\end{align*}
There is one sign change, so at most one possible crossing for $k>1$.

To establish existence, at $k=2$ we have
\[
 N_u(2,1/6)=-\frac{2632}{9075}<0,
 \qquad N_u(2,1/5)=\frac{12727}{19440}>0.
\]
Strict convexity places the minimizer between $1/6$ and $1/5$.
The tangent bound gives
\[
 n_P(2)\ge N(2,1/6)+\frac1{30}N_u(2,1/6)
 =\frac{365534}{136125}>\frac83=n_H(2).
\]
At $k=3$, $N(3,0)=n_H(3)$ but $N_u(3,0)=-1$, so
$n_P(3)<n_H(3)$. There is therefore exactly one crossing before
$k_*$. Beyond $k_*$,
\[
 n_P(k)-n_H(k)=\frac{3-k}{k^2-1}<0.
\]
Finally $R(5/2)=-13245981313/4096<0<R(3)=183002112$,
which locates the crossing in $(5/2,3)$.
\end{proof}

\subsection{Regularity and signs of the path branch}\label{app:domain-shape}
\begin{lemma}[Strict convexity on the relevant ratio interval]
\label{lem:path-strict-convex}
Put $k_*=2+\sqrt3$, and let $u(k)$ be the unique minimizer of
$N(k,u)$ for $5/2\le k<k_*$. Extend it by $u(k_*)=0$, and put
$n(k)=N(k,u(k))$. On this interval,
\[
 u'(k)<0,\qquad n'(k)>0,\qquad
 n(k)-kn'(k)>0,\qquad n''(k)>0,
\]
where derivatives at $k_*$ are taken from the left.
\end{lemma}
\begin{proof}
We already know that $N_{uu}>0$ and that $N_u(k,0)<0$ for
$1<k<k_*$. The exact rational certificate in
Appendix~\ref{app:path-convexity} traps $u(k)$ in ten rectangles
covering $5/2\le k\le k_*$ and proves, throughout those rectangles,
\[
 N_k>0,\quad N-kN_k>0,\quad N_{ku}>0,\quad
 N_{kk}N_{uu}-N_{ku}^2>0.
\]
Indeed, the certificate also proves that $N_u$ is positive on the
upper edge of each rectangle, so its unique zero lies below that edge.
Implicit differentiation of $N_u(k,u(k))=0$ now gives
\[
 u'(k)=-\frac{N_{ku}}{N_{uu}}<0,\qquad
 n'(k)=N_k,
\]
\begin{equation}\label{eq:path-n-convex}
 n''(k)=N_{kk}-\frac{N_{ku}^2}{N_{uu}}>0.
\end{equation}
The same formulas extend continuously to $k_*$, since
$N_{uu}(k_*,0)>0$. This proves the lemma.
\end{proof}

\subsection{Details of the supporting-line formulas}\label{app:support-details}
For $1/4<s<1$, solving $\Sigma_H(k)=s$ gives
\[
 k_H(s)=\frac{3s-1+\sqrt{8s^2-6s+2}}{1-s}.
\]
Substitution into $(sk+1-s)/n_H(k)$ gives $G(s)$ and
$c_H(s)$ in \eqref{eq:balanced-H-mass}. For $s\le1/4$ the
supporting point is $k=1$. For the unrestricted split family,
\[
 k_S(s)=\frac{1+\sqrt{s^2-s+1}}{1-s},\qquad 0<s<1,
\]
gives $S(s)$ and the same expression for $c_S(s)$ as in
\eqref{eq:split-mass}. This contact belongs to the outer split arc
precisely when $s\ge1/2$.

To locate coexistence more precisely, direct substitution gives
\[
 S(5/11)=\frac{2\sqrt{91}-1}{33}
 >\frac3{11}+\frac{8\sqrt7}{77}=G(5/11).
\]
This inequality is equivalent to $7\sqrt{91}>35+12\sqrt7$;
squaring twice reduces it to $2226^2>840^2\cdot7$.

Finally, on the path arc the implicit function theorem applies to
$N_u=0$ and $\Sigma(k)=s$, since $N_{uu}>0$ and $\Sigma'>0$.
Writing $n=n_P$ and $E=n-(k-1)n'$, let
$V(s)=(sk(s)+1-s)/n(k(s))$ on this branch. Its envelope derivatives are
\[
 V'(s)=\frac{k-1}{n(k)},\qquad
 V''(s)=\frac{E(k)^3}{n(k)^3n''(k)}>0.
\]
After identifying $V=P_*$, these prove the analyticity and strict convexity in
Theorem~\ref{thm:path-unique-inverse}. The limit $u(k_*)=0$
gives the split masses $(2/3,1/3,0)$ at $s=1/2$.

\section{Further properties of the feasible region}\label{app:domain-properties}
\subsection{Nonconvexity}
\begin{corollary}\label{cor:nonconvex}
The set $\Gamma$ is not convex.
\end{corollary}
\begin{proof}
For a smooth radial mass function $v(k)$, the boundary slope is
\[
 \frac{d\tau}{d\mu}=-\frac{v'}{v-kv'}.
\]
At $k_c$, rational interval substitution using
\[
 2.55453082296488<k_c<2.55453082296489,
\]
\[
 0.08539415465801<u(k_c)<0.08539415465804
\]
gives the strict bounds
\[
 -0.871<B'_-(\mu_c)<-0.870,
 \qquad -0.724<B'_+(\mu_c)<-0.722.
\]
These are exact rational bounds: the first interval follows from
opposite signs of $R$ at the endpoints and its unique root; the
second follows from the signs of $N_u$ on the two horizontal edges
over that $k$ interval and strict convexity. Substitution into the
displayed rational slope formula then gives the stated inequalities.
The left derivative is strictly smaller than the right derivative,
so $B$ is not concave. Its hypograph $\Gamma$ is therefore not convex.
\end{proof}

\subsection{Compactness and semialgebraicity}
\begin{corollary}\label{cor:semialgebraic}
The region $\Gamma$ is compact and semialgebraic.
\end{corollary}
\begin{proof}
The set equality already proved in Theorem~\ref{thm:domain} gives
a three-part representative of every pair. Write the masses as $r_i^2$,
where $r_i\ge0$ and $\sum r_i^2=1$, and let $A$ be a symmetric
$3\times3$ matrix with entries in $[0,1]$. Put $Q_{ij}=r_iA_{ij}r_j$.
The extreme pair is characterized by the polynomial conditions
\[
 0\le\tau\le\mu\le1,\quad \mu I-Q\succeq0,\quad \tau I+Q\succeq0,
 \quad \mu\det(\mu I-Q)=\tau\det(\tau I+Q)=0.
\]
The factors $\mu,\tau$ allow a zero spectral endpoint even when
zero is not an eigenvalue of the finite quotient $Q$. Principal minors express semidefiniteness
by polynomial inequalities. Tarski--Seidenberg gives semialgebraicity,
and compactness follows from the compact mass-and-block parameter space.
\end{proof}

\subsection{An implicit equation for the path arc}
\begin{proposition}[An implicit equation for the path arc]\label{prop:implicit-path}
Put $d=\mu-\tau$, $p=\mu\tau$, $T=p(1-u)^2-d^2u$, and define
\[
 \mathcal G(u;d,p)=(1-u)T^2+d^2T+d^2pu(1-u)-d(1-u)T.
\]
There is a polynomial $\mathcal Q(d,p)$ determined by
\begin{equation}\label{eq:boundary-discriminant}
 \Disc_u\mathcal G=d^{10}p^4\mathcal Q(d,p).
\end{equation}
The path boundary lies on
$\mathcal P(\mu,\tau)=\mathcal Q(\mu-\tau,\mu\tau)=0$,
where $\mathcal P$ has total degree $14$.
The unique physical arc is selected by
\eqref{eq:patharc}, rather than by the discriminant equation alone.
\end{proposition}
\begin{proof}
Set $r=k+k^{-1}=2+d^2/p$. Direct rearrangement of the mass sum gives
\[
 \frac{N}{k-1}=L(r,u)=\frac1{1-u}
 +\frac{1+u^2-ru}{r-2}+\frac{u}{1+u^2-ru}.
\]
Normalization is $L=1/d$, and clearing denominators gives
$\mathcal G=d^2(1-u)T(L-1/d)$.
On $0<u<1/k$ the clearing factors are positive. Thus
$\mathcal G=\mathcal G_u=0$ is equivalent to normalization and
$N_u=0$, proving the discriminant equation. Expanding the discriminant
gives the factor $d^{10}p^4$ and a polynomial quotient; substituting
$d=\mu-\tau$, $p=\mu\tau$ gives degree $14$ (with $86$ nonzero
monomials and coefficient $12$ at $\mu^{14}$). Continuity includes
the split endpoint. These displayed polynomial definitions specify
the equation without a long monomial expansion.
\end{proof}

\subsection{Sharpness of the three-part bound}
\begin{corollary}\label{cor:sharp-three-parts}
Three is the smallest uniform part bound for realizing all pairs in
$\Gamma$, and for attaining $m(s)$ as $0<s<1$ varies.
\end{corollary}
\begin{proof}
The domain construction gives the upper bound. For the lower bound,
maximize $L=(3\mu+5\tau)/8$ over two-part graphons. At fixed part
masses $L$ is convex in the three block values, so a maximum occurs
at a binary pattern. Patterns with $\tau=0$ give $L\le3/8$;
a complete bipartite pattern gives $L\le1/2$. A split pattern with clique mass
$c$ gives
\[
 L=\frac{\sqrt{4c-3c^2}-c/4}{2}\le\frac12,
\]
where squaring reduces the inequality to $(7c-4)^2\ge0$.
But the equal-part $H$-graphon has
$\mu=(1+\sqrt2)/3$, $\tau=1/3$, and hence
\[
 L=\frac{8+3\sqrt2}{24}>\frac12.
\]
Thus its pair has no two-part representative, and two parts do not
attain $m(3/8)$.
\end{proof}

\end{document}